\documentclass[10pt,a4paper]{amsart}
\usepackage{a4wide}
\usepackage{amsmath,amssymb,amsthm}
\usepackage[only,longmapsfrom]{stmaryrd}
\usepackage{booktabs,tikz-cd}
\usepackage{indentfirst}
\usepackage[unicode,hidelinks]{hyperref}
\hypersetup{
  pdftitle={Harish-Chandra theorem for two-parameter quantum groups: II. Centers in all ranks and a non-isomorphism theorem},
  pdfauthor={Hengyi Wang, Naihong Hu}
}

\numberwithin{equation}{section}
\newtheorem{introtheorem}{Theorem}

\newtheorem{mainresult}{Theorem}

\theoremstyle{definition}
\newtheorem{definition}{Definition}
\theoremstyle{plain}
\newtheorem{lemma}{Lemma}[section]
\newtheorem{proposition}[lemma]{Proposition}
\newtheorem{theorem}[lemma]{Theorem}
\theoremstyle{definition}
\newtheorem{remark}[lemma]{Remark}
\newtheorem{example}[lemma]{Example}

\begin{document}

\title[Harish-Chandra theorem for two-parameter quantum groups: II]{Harish-Chandra theorem for two-parameter \\ quantum groups: II. Centers in all ranks \\ and a non-isomorphism theorem}

\author[H. Wang]{Hengyi Wang}
\address{School of Mathematical Sciences, East China Normal University,
Shanghai 200241, P.~R.~China}
\email{52265500001@stu.ecnu.edu.cn}
\urladdr{\url{https://orcid.org/0009-0005-5695-2515}}

\author[N.H. Hu]{Naihong Hu}
\address{School of Mathematical Sciences, MOE Key Laboratory of Mathematics
and Engineering Applications \& Shanghai Key Laboratory of PMMP,
East China Normal University, Shanghai 200241, P.~R.~China}
\email{nhhu@math.ecnu.edu.cn}
\urladdr{\url{https://orcid.org/0000-0001-8162-8155}}
\renewcommand{\urladdrname}{ORCID}

\begin{abstract}
Let the parameters $r,s,q\in\mathbb{C}$ be transcendental over $\mathbb{Q}$,
with $r$ and $s$ algebraically independent.
In our previous paper, we determined the centers of the two-parameter
quantum groups $U_{r,s}$ and $\breve{U}_{r,s}$ in even rank.
Here we settle the remaining odd-rank case
and provide a complete description of the Harish--Chandra images and
centers for both lattice types. For the weight lattice type, we prove
that the central elements constructed earlier generate the entire center of $\breve{U}_{r,s}$.
For the root lattice type in odd rank, we show that the center of the
standard one-parameter quantum group $U_q$ appears as a tensor factor of
the center of the two-parameter quantum group $U_{r,s}$.

We also determine the centers for both lattice types in all ranks upon specializing
the parameters to $(q,q^{-1})$, the generic point of the smooth hyperbola
$rs=1$ over $\mathbb{Q}$. In rank~$n\ge 2$, this parameter specialization
alters the number of variables in the Laurent polynomial part of the center.
Consequently, neither $U_{r,s}$ nor $\breve{U}_{r,s}$ is isomorphic to its
specialized counterpart as an associative algebra.
\end{abstract}


\maketitle

\section{Introduction and main theorems}

This is a continuation of~\cite{HW}.
Throughout this paper, we work over $\mathbb{C}$.
Let the parameters $r,s,q\in\mathbb{C}$ be transcendental over $\mathbb{Q}$,
with $r$ and $s$ algebraically independent.

In even rank the Harish--Chandra homomorphism for a two-parameter
quantum group identifies its center with an algebra of Weyl group
invariants. What changes when the rank is~odd?
The homomorphism remains injective, but an extra invertible central
element occurs. In~\cite[Rem.~51]{HW} we asked whether adjoining
this element and its inverse to the central elements corresponding
to the fundamental weights suffices to generate the center.

For the weight lattice type, these generators suffice. We then determine
which monomials in these generators belong to the quantum group of
root lattice type. Already for $\mathfrak{sl}_2$, the product of two of
these generators belongs to this subalgebra although neither factor does.

We next replace $(r,s)$ by $(q,q^{-1})$ in the defining relations.
For~either lattice type, this specialization to the hyperbola $rs=1$ leaves
the Cartan part unchanged. Is the resulting quantum group isomorphic
to the original one as an associative~algebra?

\subsection{The centers of generic two-parameter quantum groups}
Let $\mathfrak{g}$ be a complex simple Lie algebra of rank $n$.
Denote by $Q$, $\Lambda$ and $W$ its root lattice, weight lattice
and Weyl group, respectively, and by $\Lambda^+$ the set of dominant
weights. Let $\alpha_i$ and $\varpi_i$ $(1\le i\le n)$ be the simple
roots and the corresponding fundamental weights.

We write $U_{r,s}$ and $\breve{U}_{r,s}$ for the two-parameter quantum
groups of root and weight lattice types, respectively, and $U_q$
and $\breve{U}_q$ for the standard one-parameter quantum groups.
The defining relations are given in Section~\ref{sec:preliminaries}.
The Cartan parts $U^0$ and $\breve{U}^0$ have bases
$\omega'_\eta\omega_\phi$ with $\eta,\phi$ in $Q$ and $\Lambda$,
respectively. Write $\omega_i=\omega_{\alpha_i}$ and
$\omega'_i=\omega'_{\alpha_i}$. We denote by $\xi$ and $\breve\xi$
the corresponding Harish--Chandra homomorphisms. Let $U^0_\flat$
and $\breve{U}^0_\flat$ be the subalgebras spanned by
$\omega'_\lambda\omega_{-\lambda}$ for $\lambda\in Q$ and
$\lambda\in\Lambda$, respectively. The Weyl group $W$ acts on
these monomials by its action on $\lambda$.

For $1\le i\le n$, let $\mathfrak{z}_{\varpi_i}$ be the central
element of $\breve{U}_{r,s}$ corresponding to the simple module of
highest weight $\varpi_i$. For $\zeta\in\Lambda$, write
$c_\zeta=\omega'_\zeta\omega_\zeta$. In odd rank, the extra invertible
central elements of $\breve{U}_{r,s}$ and $U_{r,s}$ are
$z_*^{1/\ell}=c_{\zeta_*}$ and $z_*=c_{\ell\zeta_*}$, respectively.
Here $\zeta_*$ is given in Lemma~\ref{lem:primitive} and $\ell$ is the least
positive integer such that $\ell\zeta_*\in Q$. Thus $\ell=4$ for type
$D_{2k+1}$ and $\ell=2$ otherwise.

\begin{introtheorem}[\cite{HW}]\label{thm:known}
The maps $\breve\xi$ and $\xi$ are injective.

\smallskip
\noindent\textup{(i) Weight lattice type}. We have
\begin{equation*}
  \begin{split}
    &\begin{alignedat}{3}
      &\breve\xi(Z(\breve{U}_{r,s}))=(\breve{U}^0_\flat)^W,
      &\quad &Z(\breve{U}_{r,s})=\mathbb{C}[\mathfrak{z}_{\varpi_1},\ldots,\mathfrak{z}_{\varpi_n}]
      &\quad &\text{if $n$ is even},\\[4pt]
      &\breve\xi(Z(\breve{U}_{r,s}))\supseteq(\breve{U}^0_\flat)^W
        \otimes_{\mathbb{C}}\mathbb{C}[z_*^{\pm1/\ell}],
      &\quad &Z(\breve{U}_{r,s})\supseteq\mathbb{C}[\mathfrak{z}_{\varpi_1},\ldots,\mathfrak{z}_{\varpi_n}]
        \otimes_{\mathbb{C}}\mathbb{C}[z_*^{\pm1/\ell}]
      &\quad &\text{if $n$ is odd}.
    \end{alignedat}
  \end{split}
\end{equation*}

\noindent\textup{(ii) Root lattice type}. We have
\begin{equation*}
  \begin{split}
    &\begin{alignedat}{2}
      &\xi(Z(U_{r,s}))=(U^0_\flat)^W
        &\qquad &\text{if $n$ is even},\\[3pt]
      &\xi(Z(U_{r,s}))\supseteq(U^0_\flat)^W\otimes_{\mathbb{C}}\mathbb{C}[z_*^{\pm1}]
        &\qquad &\text{if $n$ is odd}.
    \end{alignedat}
  \end{split}
\end{equation*}

\noindent In rank one, $z_*=\omega'_1\omega_1$ and
\begin{equation*}
  \begin{split}
    Z(\breve{U}_{r,s}(\mathfrak{sl}_2))&=\mathbb{C}[\mathfrak{z}_{\varpi_1},z_*^{\pm1/2}],
    \qquad Z(U_{r,s}(\mathfrak{sl}_2))=\mathbb{C}[z_*^{1/2}\mathfrak{z}_{\varpi_1},z_*^{\pm1}].
  \end{split}
\end{equation*}
Note that neither $z_*^{1/2}$ nor $\mathfrak{z}_{\varpi_1}$ belongs to
$U_{r,s}(\mathfrak{sl}_2)$, but their product is a nonzero scalar
multiple of the Casimir element $\mathcal{C}_1$.
\end{introtheorem}

Theorem~\ref{thm:known} recovers earlier results for the root lattice type.
Benkart, Kang and Lee~\cite{BKL} determined the center of
$U_{r,s}(\mathfrak{sl}_2)$ and proved the even-rank equality in
part~\textup{(ii)} for type $A_{2k}$.
Gan~\cite{Gan} and Hu and Shi~\cite{HS} proved it for
types $G_2$ and $B_{2k}$, respectively.

The case of $\mathfrak{sl}_2$ might suggest that the central elements in
Theorem~\ref{thm:known}~\textup{(i)} generate $Z(\breve{U}_{r,s})$ in every odd rank.
For each simple root, the corresponding Casimir element gives a
subalgebra of $\breve{U}^0$ containing the image of $\breve\xi$.
Using the simple reflections, we show that the intersection of these
subalgebras is precisely the image of $\breve\xi$.
However, to determine the image of $\xi$, we consider the two subscripts
of each monomial $\omega'_\eta\omega_\phi$ separately modulo $Q$. Set
$\Psi=\Lambda^+\cap Q$ and $M^+=\Lambda^+\cap\tfrac12 Q$.
In odd rank, the monomials in the $\mathfrak{z}_{\varpi_i}$ corresponding
to weights in $\Psi$ already belong to $U_{r,s}$.
For weights in $M^+\setminus\Psi$, multiplication by $z_*^{1/2}$ gives
central elements of $U_{r,s}$, as in the case of $\mathfrak{sl}_2$.
Since $z_*$ is invertible in $U_{r,s}$, we may change the exponent of
$z_*^{1/2}$ by any even integer. We choose an additive map
$h\colon M^+\to\mathbb{Z}$ (see Section~\ref{subsec:root}) such that for every
$\lambda=\sum_i a_i\varpi_i\in M^+$,
\begin{equation*}
  \begin{split}
    Y_\lambda&:=z_*^{h(\lambda)/2}\prod_{i=1}^n\mathfrak{z}_{\varpi_i}^{a_i}
      \in Z(U_{r,s}).
  \end{split}
\end{equation*}
Then $Y_\lambda Y_\mu=Y_{\lambda+\mu}$.
For $\lambda\in M^+\setminus\Psi$, the image $\xi(Y_\lambda)$ lies outside
the subalgebra in Theorem~\ref{thm:known}~\textup{(ii)}.

Our first main result is as follows.

\begin{mainresult}\label{thm:center}
\textup{(i) Weight lattice type}. We have
\begin{equation*}
  \begin{split}
    &\begin{alignedat}{3}
      &\breve\xi(Z(\breve{U}_{r,s}))=(\breve{U}^0_\flat)^W,
      &\hspace{.84em} &Z(\breve{U}_{r,s})=\mathbb{C}[\mathfrak{z}_{\varpi_1},\ldots,\mathfrak{z}_{\varpi_n}]
      &\hspace{.84em} &\text{if $n$ is even},\\[4pt]
      &\breve\xi(Z(\breve{U}_{r,s}))=(\breve{U}^0_\flat)^W
        \otimes_{\mathbb{C}}\mathbb{C}[z_*^{\pm1/\ell}],
      &\hspace{.84em} &Z(\breve{U}_{r,s})=\mathbb{C}[\mathfrak{z}_{\varpi_1},\ldots,\mathfrak{z}_{\varpi_n}]
        \otimes_{\mathbb{C}}\mathbb{C}[z_*^{\pm1/\ell}]
      &\hspace{.84em} &\text{if $n$ is odd}.
    \end{alignedat}
  \end{split}
\end{equation*}
Here $\mathfrak{z}_{\varpi_1},\ldots,\mathfrak{z}_{\varpi_n}$ are algebraically independent.

\smallskip
\noindent\textup{(ii) Root lattice type}. We have
\begin{equation*}
  \begin{split}
    &\begin{alignedat}{3}
      &\xi(Z(U_{r,s}))=(U^0_\flat)^W,
      &\hspace{.84em} &Z(U_{r,s})\cong\mathbb{C}[\Psi]
      &\hspace{.84em} &\text{if $n$ is even},\\[4pt]
      &\xi(Z(U_{r,s}))=\breve\xi(Z(\breve{U}_{r,s}))\cap U^0,
      &\hspace{.84em} &Z(U_{r,s})\cong\mathbb{C}[M^+]\otimes_{\mathbb{C}}\mathbb{C}[z_*^{\pm1}]
      &\hspace{.84em} &\text{if $n$ is odd}.
    \end{alignedat}
  \end{split}
\end{equation*}
In odd rank, the inclusion in Theorem~\ref{thm:known}~\textup{(ii)} is strict.
\end{mainresult}

To make Theorem~\ref{thm:center}~\textup{(ii)} more explicit, we give a basis of $Z(U_{r,s})$
in all ranks and determine the above intersection in odd rank
(see Theorem~\ref{thm:root}).
In even rank, the indecomposable elements of $\Psi$ form its minimal
generating set, and their additive relations give the defining binomial
relations of $\mathbb{C}[\Psi]$ (cf.~\cite[Sec.~5]{CHW}).
In odd rank, apart from $z_*^{\pm1}$, we may take the generators and
relations of $\mathbb{C}[M^+]\cong Z(U_q)$
(see Theorem~\ref{thm:one}~\textup{(i)}, \cite[Secs.~3 and~4]{LXZ}
and~\cite[Thm.~2.5]{DZ}).
See Example~\ref{ex:rootA} for types $A_1$ and $A_3$.

Our explicit description of the Harish--Chandra image in Theorem~\ref{thm:center}~\textup{(i)} suggests that
Batra and Yamane's characterization for generalized quantum groups~\cite[Thm.~10.4]{BY}
may also hold for finite-index extensions of the root lattice.

\subsection{Invertible central elements and their implications for non-isomorphism}\label{subsec:noniso}
The pair $(r,s)$ represents the generic point of the two-dimensional torus
over $\mathbb{Q}$, and $(q,q^{-1})$ represents the generic point of the
smooth hyperbola $rs=1$ in this torus.
We do not consider further specializations to the smooth closed points
$(t,t^{-1})$ with $t$ a root of unity, where additional central elements
may occur.

Throughout this paper, specialization refers to the substitution of
parameters in the defining relations, with the ground field $\mathbb{C}$
fixed. We denote by $\breve{U}_{q,q^{-1}}$ and $U_{q,q^{-1}}$ the
specializations of $\breve{U}_{r,s}$ and $U_{r,s}$ at $(q,q^{-1})$,
respectively. The standard one-parameter quantum
groups $\breve{U}_q$ and $U_q$ are obtained by imposing the additional
relations $c_\lambda=1$ for $\lambda\in\Lambda$ and $\lambda\in Q$,
respectively.

When $n=1$ and $rs^{-1}=q^2$, we have Hopf algebra isomorphisms
\begin{equation*}
  \begin{split}
    U_{r,s}&\xrightarrow{\sim}U_{q,q^{-1}},\qquad
    \breve{U}_{r,s}\xrightarrow{\sim}\breve{U}_{q,q^{-1}}
  \end{split}
\end{equation*}
given by $f_1\mapsto\frac{q-q^{-1}}{r-s}f_1$ and the identity
on the other generators.

For $n\ge2$, however, neither $U_{r,s}$ nor $\breve{U}_{r,s}$ is isomorphic
to its specialized counterpart as a~$\mathbb{C}$-algebra.

Indeed, the difference between $Z(\breve{U}_{r,s})$ and $Z(\breve{U}_{q,q^{-1}})$
can already be seen from the action of the Cartan elements $c_\zeta$
with $\zeta\in\Lambda$. We have
\begin{equation*}
  \begin{split}
    c_\zeta e_i c_\zeta^{-1}
      &=(rs)^{\langle\alpha_i,\zeta\rangle-\langle\zeta,\alpha_i\rangle}e_i,
  \end{split}
\end{equation*}
where $\langle\,\cdot\,,\,\cdot\,\rangle$ is the Euler form in Definition~\ref{def:two}.
Thus $c_\zeta$ is central in $\breve{U}_{r,s}$ if and only if
$\zeta$ lies in the radical of the skew-symmetric part of $\langle\,\cdot\,,\,\cdot\,\rangle$.
At $(q,q^{-1})$, every $c_\zeta$ is central,
while the canonical homomorphism $p\colon\breve{U}_{q,q^{-1}}\to\breve{U}_q$
sends each of them to~$1$.
For both lattice types, the Harish--Chandra images reflect this difference
(see Remark~\ref{rem:comparison}).

On every weight module of type~$1$ for $\breve{U}_{q,q^{-1}}$, each $c_\zeta$
acts as the identity. On the Cartan part, $p$ records the difference
of the two subscripts. To recover their
sum, we extend the first component of the $Q$-bigrading
in~\cite[Sec.~5.1]{HP} to a $\Lambda$-grading $\deg_1$ on
$\breve{U}_{q,q^{-1}}$. With $K_\lambda$ denoting the
Cartan generators of $\breve{U}_q$, we have
\begin{equation*}
  \begin{split}
    p(\omega'_\eta\omega_\phi)&=K_{\phi-\eta},\qquad
    \deg_1(\omega'_\eta\omega_\phi)=\eta+\phi.
  \end{split}
\end{equation*}

Since $\deg_1 c_\mu=2\mu$, the quotient $\breve{U}_q$ inherits a
$\Lambda/2\Lambda$-grading. Let $x\in\breve{U}_q$ be homogeneous of
degree $\delta+2\Lambda$. For each $\mu\in\Lambda$, the fiber $p^{-1}(x)$
contains a unique element of degree $\delta+2\mu$. If $x$ is central,
so are all these lifts. The map $T_\delta$ used in this construction is a
lift of the Fourier projection onto the component of degree $\delta+2\Lambda$
(see Lemma~\ref{lem:quotient} and Remark~\ref{rem:fourier}).
In this way we determine $Z(\breve{U}_{q,q^{-1}})$ before proving the Harish--Chandra isomorphism.

By the Harish--Chandra isomorphism for $\breve{U}_q$, its center is concentrated
in degree zero. Thus each $x\in Z(\breve{U}_q)$ has a unique degree-zero central lift.
Multiplying this lift by $c_\lambda$, $\lambda\in\Lambda$, gives all the
homogeneous elements in $p^{-1}(x)$.
For the root lattice type, we use the basis $\{C_{T(\lambda)}\mid\lambda\in M^+\}$
of $Z(U_q)$ given in Theorem~\ref{thm:one}~\textup{(i)}.
The degree-zero lift of $C_{T(\lambda)}$ belongs to $U_{q,q^{-1}}$
if and only if $\lambda\in\Psi$. In the same fiber, however, the lift
of degree $2\lambda$ belongs to $U_{q,q^{-1}}$ for every $\lambda\in M^+$
(see~Section~\ref{subsec:rootdouble}).

For either lattice type, the invertible central elements span a Laurent
polynomial algebra in $n$ variables at $(q,q^{-1})$. For generic $r,s$,
they span $\mathbb{C}$ in even rank and a Laurent polynomial algebra
in one variable in odd rank.
This gives the following~result.

\begin{mainresult}\label{thm:noniso}
\textup{(i)} For any rank $n$, we have the following $\mathbb{C}$-algebra isomorphisms.
\begin{equation*}
  \begin{split}
    Z(\breve{U}_{q,q^{-1}})&\cong Z(\breve{U}_q)\otimes_{\mathbb{C}}
      \mathbb{C}\bigl[(\omega'_{\varpi_i}\omega_{\varpi_i})^{\pm1}
                     \mid 1\le i\le n\bigr],\\
    Z(U_{q,q^{-1}})&\cong Z(U_q)\otimes_{\mathbb{C}}
      \mathbb{C}\bigl[(\omega'_i\omega_i)^{\pm1}
                     \mid 1\le i\le n\bigr].
  \end{split}
\end{equation*}

\noindent\textup{(ii)} For a $\mathbb{C}$-algebra $A$, let $Z_{\mathrm{u}}(A)$
denote the subalgebra of $Z(A)$ spanned by its invertible elements.
We have
\begin{equation*}
  \begin{split}
    &\begin{alignedat}{2}
      Z_{\mathrm{u}}(\breve{U}_{r,s})
        &=\begin{cases}
          \mathbb{C} &\text{if $n$ is even},\\
          \mathbb{C}[z_*^{\pm1/\ell}] &\text{if $n$ is odd},
        \end{cases}
      &\qquad Z_{\mathrm{u}}(U_{r,s})
        &=\begin{cases}
          \mathbb{C} &\text{if $n$ is even},\\
          \mathbb{C}[z_*^{\pm1}] &\text{if $n$ is odd},
        \end{cases}\\[8pt]
      Z_{\mathrm{u}}(\breve{U}_{q,q^{-1}})
        &=\mathbb{C}\bigl[(\omega'_{\varpi_i}\omega_{\varpi_i})^{\pm1}\mid 1\le i\le n\bigr],
      &\qquad Z_{\mathrm{u}}(U_{q,q^{-1}})
        &=\mathbb{C}\bigl[(\omega'_i\omega_i)^{\pm1}\mid 1\le i\le n\bigr].
    \end{alignedat}
  \end{split}
\end{equation*}
\smallskip
\noindent\textup{(iii)} If $n\ge2$, neither $\breve{U}_{r,s}$ nor $U_{r,s}$
is isomorphic as an associative $\mathbb{C}$-algebra to its specialization
at $(q,q^{-1})$, which represents the generic point of the smooth hyperbola $rs=1$ over $\mathbb{Q}$.
\end{mainresult}

In Section~\ref{sec:preliminaries} we recall the definitions of the quantum
groups and the known results on the centers of $U_q$ and $\breve{U}_q$
(Theorem~\ref{thm:one}).
Section~\ref{sec:odd} is devoted to the proof of Theorem~\ref{thm:center}.
In Section~\ref{sec:double} we determine the centers at $(q,q^{-1})$
and prove Theorem~\ref{thm:noniso}.

\section{Definitions and known results}\label{sec:preliminaries}

All rational powers of the parameters are chosen compatibly.
The results recalled in this paper are understood over $\mathbb{C}$
by extension of scalars whenever necessary.

For a Hopf algebra with antipode $S$
and comultiplication $\Delta(x)=\sum_{(x)}x_{(1)}\otimes x_{(2)}$,
the left and right adjoint actions are given by
\begin{equation*}
  \begin{split}
    (\operatorname{ad}_l x)(y)&=\sum_{(x)}x_{(1)}yS(x_{(2)}),\qquad
    (\operatorname{ad}_r x)(y)=\sum_{(x)}S(x_{(1)})yx_{(2)}.
  \end{split}
\end{equation*}

\subsection{One-parameter quantum groups}

\begin{definition}\label{def:one}
Let $\alpha_1,\ldots,\alpha_n$ be the simple roots and $(c_{ij})$ the
Cartan matrix, where $c_{ij}=(\alpha_j,\alpha_i^\vee)$.
Set $q_i=q^{(\alpha_i,\alpha_i)/2}$, where
$(\alpha,\alpha)=2$ for short roots. The one-parameter quantum group
$\breve{U}_q=\breve{U}_q(\mathfrak{g})$ of weight lattice type is the
Hopf algebra over $\mathbb{C}$ generated by $E_i,F_i$ $(1\le i\le n)$
and $K_\lambda$ $(\lambda\in\Lambda)$. Set $K_i=K_{\alpha_i}$.
The defining relations are
\begin{equation*}
  \begin{split}
    &K_0=1,\qquad K_\lambda K_\mu=K_{\lambda+\mu},\qquad
    [E_i,F_j]=\delta_{ij}\frac{K_i-K_i^{-1}}{q_i-q_i^{-1}},\\
    &K_\lambda E_i K_{-\lambda}=q^{(\lambda,\alpha_i)}E_i,\qquad
    K_\lambda F_i K_{-\lambda}=q^{-(\lambda,\alpha_i)}F_i,\\
    &(\operatorname{ad}_l E_i)^{1-c_{ij}}(E_j)=0,\qquad
    (\operatorname{ad}_r F_i)^{1-c_{ij}}(F_j)=0\qquad(i\ne j).
  \end{split}
\end{equation*}
Each $K_\lambda$ is group-like and
$\Delta(E_i)=E_i\otimes 1+K_i\otimes E_i$,
$\Delta(F_i)=1\otimes F_i+F_i\otimes K_i^{-1}$.
The Hopf subalgebra generated by $E_i,F_i,K_i^{\pm1}$ $(1\le i\le n)$
is the quantum group $U_q=U_q(\mathfrak{g})$ of root lattice type.
\end{definition}

Let $\rho$ be the half sum of the positive roots and $\pi$ the canonical
projection onto $U_q^0$ or $\breve{U}_q^0$ in the triangular
decomposition. Set
\begin{equation*}
  \begin{split}
    U^0_{q,\mathrm{ev}}&=\bigoplus_{\mu\in Q\cap 2\Lambda}
        \mathbb{C} K_\mu,\qquad
    \breve{U}^0_{q,\mathrm{ev}}=\bigoplus_{\mu\in 2\Lambda}
        \mathbb{C} K_\mu,
  \end{split}
\end{equation*}
where $W$ acts by $w(K_\mu)=K_{w\mu}$.
The Harish--Chandra homomorphisms are given by
\begin{equation*}
  \begin{split}
    \xi_q&=\gamma_{-\rho}\circ\pi|_{Z(U_q)},\qquad
    \breve\xi_q=\gamma_{-\rho}\circ\pi|_{Z(\breve{U}_q)},\qquad
    \gamma_{-\rho}(K_\lambda)=q^{-(\rho,\lambda)}K_\lambda .
  \end{split}
\end{equation*}
Let $L_q(\varpi_i)$ be the simple $\breve{U}_q$-module of highest weight $\varpi_i$.
For a finite-dimensional $\breve{U}_q$-module $V$ of type~$1$, denote by
$C_V$ the unique element of $Z(\breve{U}_q)$ satisfying
\begin{equation*}
  \begin{split}
    \breve\xi_q(C_V)&=\sum_{\mu\in\Lambda}(\dim V_\mu)K_{-2\mu},
  \end{split}
\end{equation*}
where $V_\mu$ is the weight space of weight $\mu$.
Note that we use $K_{-2\mu}$ in place of $K_{2\mu}$
(see, e.g.,~\cite{D} for the latter convention).

The structure of the center of a one-parameter quantum group was
studied in~\cite{R,T,JL}. For $U_q$ the center is isomorphic to a
monoid algebra~\cite{LXZ,DZ}, while for $\breve{U}_q$ it is a
polynomial algebra~\cite{T,E,D}. We recall these results in the
following form.

\begin{introtheorem}\label{thm:one}
\textup{(i) Root lattice type}.
Let $H$ be the minimal
set of generators of the monoid $M^+=\Lambda^+\cap\tfrac12 Q$. For $\lambda=\sum_i a_i\varpi_i\in M^+$, set
$T(\lambda)=\bigotimes_i L_q(\varpi_i)^{\otimes a_i}$. Then
the elements $C_{T(\lambda)}=\prod_i C_{L_q(\varpi_i)}^{a_i}$, $\lambda\in M^+$,
form a basis of $Z(U_q)$. Moreover, we have
\begin{equation*}
  \begin{split}
    \xi_q\colon Z(U_q)&\xrightarrow{\ \sim\ }(U^0_{q,\mathrm{ev}})^W,\qquad
    Z(U_q)=\mathbb{C}[C_{T(\lambda)}\mid\lambda\in H]
    \cong\mathbb{C}[X_\lambda\mid\lambda\in H]/I_H .
  \end{split}
\end{equation*}
Here $I_H$ is the kernel of the algebra homomorphism given by
$X_\lambda\mapsto C_{T(\lambda)}$. We have $I_H\ne0$ if and only if
$\mathfrak{g}$ is of type $A_n$ $(n\ge2)$,
$D_{2k+1}$ or $E_6$.

\smallskip
\noindent\textup{(ii) Weight lattice type}. We have
\begin{equation*}
  \begin{split}
    \breve\xi_q\colon Z(\breve{U}_q)&\xrightarrow{\ \sim\ }
      (\breve{U}^0_{q,\mathrm{ev}})^W,\qquad
    Z(\breve{U}_q)=\mathbb{C}[C_{L_q(\varpi_1)},\ldots,C_{L_q(\varpi_n)}],
  \end{split}
\end{equation*}
where the $n$ generators are algebraically independent.
\end{introtheorem}

\subsection{Two-parameter quantum groups}\label{subsec:two}
We follow~\cite{BGH,HP,PHR} and~\cite[Defs.~1 and~39]{HW}.

\begin{definition}\label{def:two}
Set $d_i=(\alpha_i,\alpha_i)/2$, $r_i=r^{d_i}$ and $s_i=s^{d_i}$.
The Euler form on the $\mathbb{Q}$-span of the simple roots is given by
\begin{equation*}
  \begin{split}
    \langle i,j\rangle:=\langle\alpha_i,\alpha_j\rangle
    &=\begin{cases}
      d_i c_{ij} &\text{if } i<j,\\
      d_i &\text{if } i=j,\\
      0 &\text{if } i>j.
    \end{cases}
  \end{split}
\end{equation*}
For type $D_n$, we take $\langle n-1,n\rangle=-1$ and
$\langle n,n-1\rangle=1$ instead. The two-parameter quantum group $\breve{U}_{r,s}=\breve{U}_{r,s}(\mathfrak{g})$
of weight lattice type is the Hopf algebra over $\mathbb{C}$ generated by
$e_i,f_i$ $(1\le i\le n)$ and $\omega_\lambda,\omega'_\lambda$
$(\lambda\in\Lambda)$. Set $\omega_i=\omega_{\alpha_i}$ and $\omega'_i=\omega'_{\alpha_i}$. The defining relations are
\begin{equation*}
  \begin{split}
    &\omega_0=\omega'_0=1,\qquad
      \omega_\lambda\omega_\mu=\omega_{\lambda+\mu},\qquad
      \omega'_\lambda\omega'_\mu=\omega'_{\lambda+\mu},\qquad
      \omega_\lambda\omega'_\mu=\omega'_\mu\omega_\lambda,\\
    &\omega_\lambda e_i\omega_{-\lambda}
       =r^{\langle\alpha_i,\lambda\rangle}s^{-\langle\lambda,\alpha_i\rangle}e_i,\qquad
      \omega_\lambda f_i\omega_{-\lambda}
       =r^{-\langle\alpha_i,\lambda\rangle}s^{\langle\lambda,\alpha_i\rangle}f_i,\\
    &\omega'_\lambda e_i\omega'_{-\lambda}
       =r^{-\langle\lambda,\alpha_i\rangle}s^{\langle\alpha_i,\lambda\rangle}e_i,\qquad
      \omega'_\lambda f_i\omega'_{-\lambda}
       =r^{\langle\lambda,\alpha_i\rangle}s^{-\langle\alpha_i,\lambda\rangle}f_i,\\
    &[e_i,f_j]=\delta_{ij}\frac{\omega_i-\omega'_i}{r_i-s_i},\qquad
      (\operatorname{ad}_l e_i)^{1-c_{ij}}(e_j)=0,\quad
      (\operatorname{ad}_r f_i)^{1-c_{ij}}(f_j)=0\quad(i\ne j).
  \end{split}
\end{equation*}
The elements $\omega_\lambda,\omega'_\lambda$ are group-like and
$\Delta(e_i)=e_i\otimes 1+\omega_i\otimes e_i$,
$\Delta(f_i)=1\otimes f_i+f_i\otimes\omega'_i$.
The Hopf subalgebra generated by $e_i,f_i,\omega_i^{\pm1},(\omega'_i)^{\pm1}$
$(1\le i\le n)$ is the quantum group $U_{r,s}=U_{r,s}(\mathfrak{g})$
of root lattice type.
\end{definition}

Let $\pi$ be the projection onto $U^0$ or $\breve{U}^0$. Set
\begin{equation*}
  \begin{split}
    U^0_\flat&=\bigoplus_{\lambda\in Q}\mathbb{C}\omega'_\lambda\omega_{-\lambda},
    \qquad
    \breve{U}^0_\flat=\bigoplus_{\lambda\in\Lambda}\mathbb{C}\omega'_\lambda\omega_{-\lambda},
  \end{split}
\end{equation*}
where $W$ acts by $w(\omega'_\lambda\omega_{-\lambda})=\omega'_{w\lambda}\omega_{-w\lambda}$.
For each $\mu\in\Lambda$, define the
character $\varrho^\mu$ of $\breve{U}^0$ by
\begin{equation*}
  \begin{split}
    \varrho^\mu(\omega'_\eta\omega_\phi)
    &=r^{\langle\mu,\phi\rangle-\langle\eta,\mu\rangle}
      s^{\langle\mu,\eta\rangle-\langle\phi,\mu\rangle}.
  \end{split}
\end{equation*}
The Harish--Chandra homomorphisms are given by
\begin{equation*}
  \begin{split}
    \xi&=\gamma_{-\rho}\circ\pi|_{Z(U_{r,s})},\qquad
    \breve\xi=\gamma_{-\rho}\circ\pi|_{Z(\breve{U}_{r,s})},\qquad
    \gamma_{-\rho}(\omega'_\eta\omega_\phi)
      =\varrho^{-\rho}(\omega'_\eta\omega_\phi)\omega'_\eta\omega_\phi .
  \end{split}
\end{equation*}
Let $L(\varpi_i)$ be the finite-dimensional simple $\breve{U}_{r,s}$-module
of type~$1$ with highest weight $\varpi_i$ and $\mathfrak{z}_{\varpi_i}$
the corresponding central element constructed in~\cite[Sec.~6]{HW}.
By the proof of \cite[Prop.~47]{HW}, we have
\begin{equation*}
  \begin{split}
    \breve\xi(\mathfrak{z}_{\varpi_i})
      &=\sum_{\mu\in\Lambda}\bigl(\dim L(\varpi_i)_\mu\bigr)\omega'_\mu\omega_{-\mu}.
  \end{split}
\end{equation*}

\section{The Harish--Chandra isomorphism for two-parameter quantum groups}\label{sec:odd}

In this section we study the centers of two-parameter quantum groups
at $(r,s)$, which represents the generic point of the two-dimensional torus over $\mathbb{Q}$.
We first determine the Harish--Chandra image for the weight lattice type
and then use a grading to pass to the root lattice type.

Let $Q^+=\sum_i\mathbb{Z}_{\ge0}\alpha_i$. Denote by $\sigma_i$ the simple
reflection corresponding to $\alpha_i$.

Write $\breve{U}=\breve{U}_{r,s}$ as in Definition~\ref{def:two},
$C=(c_{ij})$ and $D=\operatorname{diag}(d_1,\ldots,d_n)$. Set
\begin{equation*}
  \begin{split}
    R_{ij}&=\langle\alpha_j,\alpha_i\rangle,\qquad
    S_{ij}=-\langle\alpha_i,\alpha_j\rangle,\qquad \text{then}\quad R-S=DC .
  \end{split}
\end{equation*}
In the following, we write each weight as a column vector with respect
to the basis of simple roots.
For $u=\omega'_\eta\omega_\phi$, we have
$ue_i=\varrho^{\alpha_i}(u)e_i u$ and
$uf_i=\varrho^{-\alpha_i}(u)f_i u$.

The $Q$-grading on $\breve{U}$ is given by $\deg_Q e_i=\alpha_i$,
$\deg_Q f_i=-\alpha_i$ and $\deg_Q\omega_\lambda=\deg_Q\omega'_\lambda=0$.
For $u\in\breve{U}_\beta$
and $\gamma\in Q$, we have
$\omega_\gamma\omega'_{-\gamma}u=(rs^{-1})^{(\gamma,\beta)}
u\omega_\gamma\omega'_{-\gamma}$. Hence, if the component of a central
element in $\breve{U}_\beta$ is nonzero, then $(\gamma,\beta)=0$ for
all $\gamma\in Q$. It follows that $\beta=0$, that is,
$Z(\breve{U})\subseteq\breve{U}_0$.
By the triangular decomposition, for $z\in\breve{U}_0$ we have
\begin{equation*}
  \begin{split}
    z&=\sum_{\nu\in Q^+}z_\nu,\qquad
    z_\nu\in U^-_{-\nu}\breve{U}^0U^+_\nu,\qquad \pi(z)=z_0 .
  \end{split}
\end{equation*}
For $z\in Z(\breve{U})$, we have $\breve\xi(z)=\gamma_{-\rho}(z_0)$
(see~\cite[Def.~18 and Sec.~6]{HW}).

\subsection{The Casimir element corresponding to a simple root}
The following two lemmas are motivated by Tanisaki's proofs of
Theorem~3.1.2~(i) and Lemma~3.1.3 in~\cite{T}.

\begin{lemma}\label{lem:restriction}
Let $z\in Z(\breve{U})$. For each $i$, $1\le i\le n$, we have
\begin{equation*}
  \begin{split}
    \left[e_i,\sum_{m\ge0}z_{m\alpha_i}\right]&=0,\qquad
    \sum_{m\ge0}z_{m\alpha_i}=\sum_{m=0}^N f_i^m b_m e_i^m,\quad b_m\in\breve{U}^0 .
  \end{split}
\end{equation*}
In particular, $b_0=\pi(z)$.
\end{lemma}

\begin{proof}
Fix $i$. We consider the sum $\sum_{m\ge0}z_{m\alpha_i}$.
By the triangular decomposition,
$\breve{U}=\bigoplus_{\beta,\gamma\in Q^+}U^-_{-\beta}\breve{U}^0U^+_\gamma$.
We call $(-\beta,\gamma)$ the pair of degrees of the component in
$U^-_{-\beta}\breve{U}^0U^+_\gamma$. Since $z\in Z(\breve{U})$, we have
\begin{equation*}
  \begin{split}
    0=[e_i,z]
    &=\sum_{m\ge0}[e_i,z_{m\alpha_i}]
      +\sum_{\nu\in Q^+\setminus\mathbb{Z}_{\ge0}\alpha_i}[e_i,z_\nu].
  \end{split}
\end{equation*}
By the relation $[e_i,f_j]=\delta_{ij}(\omega_i-\omega'_i)/(r_i-s_i)$,
$[e_i,U^-_{-\nu}]\subseteq U^-_{-\nu+\alpha_i}\breve{U}^0$.
Here $U^-_{-\nu+\alpha_i}=0$ if $\nu-\alpha_i\notin Q^+$.
Hence the components of $[e_i,z_\nu]$ can have only the
pairs of degrees $(-\nu+\alpha_i,\nu)$ and $(-\nu,\nu+\alpha_i)$.

For the first sum, the two pairs are
$\bigl(-(m-1)\alpha_i,m\alpha_i\bigr)$ for $m\ge1$ and
$\bigl(-m\alpha_i,(m+1)\alpha_i\bigr)$ for $m\ge0$. In particular,
both degrees are in $\mathbb{Z}\alpha_i$.

For the second sum, write $\nu=\sum_j c_j\alpha_j$. Since
$\nu\notin\mathbb{Z}_{\ge0}\alpha_i$, there exists a $j\ne i$ such
that $c_j>0$. In either pair, the coefficients of $\alpha_j$ in
the two degrees are $-c_j$ and $c_j$, respectively. Hence no component
of the second sum can have the same pair of degrees as a component
of the first sum. By the above direct sum decomposition, each sum is
zero. In particular,
\begin{equation*}
  \begin{split}
    \left[e_i,\sum_{m\ge0}z_{m\alpha_i}\right]
      &=\sum_{m\ge0}[e_i,z_{m\alpha_i}]=0 .
  \end{split}
\end{equation*}
Notice that this does not imply $[e_i,z_{m\alpha_i}]=0$ for each
$m$. In fact, for $m\ge0$, we have
\begin{equation*}
  \begin{split}
    (-\nu,\nu+\alpha_i)&=(-m\alpha_i,(m+1)\alpha_i)
       \quad\Longleftrightarrow\quad \nu=m\alpha_i,\\
    (-\nu+\alpha_i,\nu)&=(-m\alpha_i,(m+1)\alpha_i)
       \quad\Longleftrightarrow\quad \nu=(m+1)\alpha_i .
  \end{split}
\end{equation*}
Hence the two components of $[e_i,z_{m\alpha_i}]$ and
$[e_i,z_{(m+1)\alpha_i}]$ of degrees $(-m\alpha_i,(m+1)\alpha_i)$
have sum zero.

Since $U^-_{-m\alpha_i}=\mathbb{C} f_i^m$ and
$U^+_{m\alpha_i}=\mathbb{C} e_i^m$, we have
$z_{m\alpha_i}=f_i^m b_m e_i^m$ for some $b_m\in\breve{U}^0$.
Taking $m=0$, we get $b_0=z_0=\pi(z)$.
\end{proof}

In particular, for the pair $(0,\alpha_i)$, the first identity in
Lemma~\ref{lem:restriction} gives
\begin{equation*}
  \begin{split}
    [e_i,b_0]&=-\frac{\omega_i-\omega'_i}{r_i-s_i}\,b_1e_i ,
  \end{split}
\end{equation*}
where $b_1=0$ if $N=0$. Thus $b_0$ need not commute with $e_i$.
We first consider $b_N$.

For each simple root $\alpha_i$, let
$\mathcal{C}_i:=f_i e_i+\frac{r_i\omega_i+s_i\omega'_i}{(s_i-r_i)^2}$
be the corresponding Casimir element (see \cite[Ex.~44]{HW}).

\begin{lemma}\label{lem:expansion}
Fix $i$ and let $N\ge0$. Suppose $b_0,\ldots,b_N\in\breve{U}^0$ and
$\bigl[e_i,\sum_{m=0}^N f_i^m b_m e_i^m\bigr]=0$.
Then there exist $a_0,\ldots,a_N\in\breve{U}^0$ such that
\begin{equation*}
  \begin{split}
    \sum_{m=0}^N f_i^m b_m e_i^m
    &=\sum_{m=0}^N a_m \mathcal{C}_i^m,
    \qquad [e_i,a_m]=0\quad(0\le m\le N).
  \end{split}
\end{equation*}
\end{lemma}

\begin{proof}
We prove the lemma by induction on $N$. For $N=0$ we have
$[e_i,b_0]=0$. Take $a_0=b_0$.

Suppose $N\ge1$ and the lemma holds for $N-1$.
Since $[e_i,f_i^m]\in f_i^{m-1}\breve{U}^0$ for $m\ge1$, the component
of $\bigl[e_i,\sum_{m=0}^N f_i^m b_m e_i^m\bigr]$ in
$f_i^N\breve{U}^0e_i^{N+1}$ is $f_i^N[e_i,b_N]e_i^N=0$.
By the triangular decomposition, $[e_i,b_N]=0$. Thus, for each
monomial $\omega'_\eta\omega_\phi$ in $b_N$ with nonzero coefficient,
$\varrho^{\alpha_i}(\omega'_\eta\omega_\phi)=1$. Hence
$[f_i,b_N]=0$.

The element $\mathcal{C}_i^N$ commutes with $e_i$ and has component $f_i^Ne_i^N$
in $f_i^N\breve{U}^0e_i^N$. Since $b_N$ commutes with both $e_i$ and
$f_i$, we have
\begin{equation*}
  \begin{split}
    \sum_{m=0}^N f_i^m b_m e_i^m
    -b_N \mathcal{C}_i^N
    &=\sum_{m=0}^{N-1} f_i^m b'_m e_i^m,\qquad b'_m\in\breve{U}^0,\\
    \left[e_i,\sum_{m=0}^{N-1} f_i^m b'_m e_i^m\right]&=0 .
  \end{split}
\end{equation*}
By the induction hypothesis, we have
\begin{equation*}
  \begin{split}
    \sum_{m=0}^{N-1} f_i^m b'_m e_i^m
    &=\sum_{m=0}^{N-1} a_m \mathcal{C}_i^m,
    \qquad a_m\in\breve{U}^0,\quad [e_i,a_m]=0 .
  \end{split}
\end{equation*}
Take $a_N=b_N$. Combining the above identities, we get
\begin{equation*}
  \begin{split}
    \sum_{m=0}^N f_i^m b_m e_i^m
    &=\sum_{m=0}^{N-1} a_m \mathcal{C}_i^m
      +b_N \mathcal{C}_i^N
      =\sum_{m=0}^N a_m \mathcal{C}_i^m .\qedhere
  \end{split}
\end{equation*}
\end{proof}

For convenience, denote by
$\{a\in\breve{U}^0\mid ae_i=e_i a\}[\omega_i+\omega'_i]$
the subalgebra of $\breve{U}^0$ consisting of the elements
$\sum_{m=0}^N a_m(\omega_i+\omega'_i)^m$, where $a_m\in\breve{U}^0$
and $[e_i,a_m]=0$ for $0\le m\le N$.

\begin{proposition}\label{prop:local}
For any $z\in Z(\breve{U})$ and $1\le i\le n$, we have
\begin{equation*}
  \begin{split}
    \breve\xi(z)&\in\{a\in\breve{U}^0\mid ae_i=e_i a\}[\omega_i+\omega'_i].
  \end{split}
\end{equation*}
\end{proposition}

\begin{proof}
Fix $i$. By Lemmas~\ref{lem:restriction} and~\ref{lem:expansion},
we have
\begin{equation*}
  \begin{split}
    \sum_{m\ge0}z_{m\alpha_i}
    &=z_0+\sum_{m=1}^N f_i^m b_m e_i^m
    =\sum_{m=0}^N a_m \mathcal{C}_i^m,
      \qquad a_m\in\breve{U}^0,\quad [e_i,a_m]=0 .
  \end{split}
\end{equation*}
By definition, $\pi(z)=z_0=\pi(\sum_{m\ge0}z_{m\alpha_i})$. Moreover, $f_i e_i$ commutes with
$\breve{U}^0$ and $\pi((f_i e_i)^j)=0$ for $j>0$. Hence
\begin{equation*}
  \begin{split}
    \pi(z)=z_0
    &=\sum_{m=0}^N a_m\pi(\mathcal{C}_i^m)
      =\sum_{m=0}^N a_m\left(\frac{r_i\omega_i+s_i\omega'_i}{(s_i-r_i)^2}\right)^m .
  \end{split}
\end{equation*}
Since each monomial in $a_m$ commutes with $e_i$, we have
$[e_i,\gamma_{-\rho}(a_m)]=0$.
Note that $(\rho,\alpha_i)=d_i$ implies
$\varrho^{-\rho}(\omega_i)/\varrho^{-\rho}(\omega'_i)
=(rs^{-1})^{-d_i}=s_i/r_i$. Hence
\begin{equation*}
  \begin{split}
    \gamma_{-\rho}(r_i\omega_i+s_i\omega'_i)
    &=s_i\varrho^{-\rho}(\omega'_i)(\omega_i+\omega'_i),\\
    \breve\xi(z)=\gamma_{-\rho}(\pi(z))
    &=\sum_{m=0}^N\left(\frac{s_i\varrho^{-\rho}(\omega'_i)}{(s_i-r_i)^2}\right)^m
      \gamma_{-\rho}(a_m)(\omega_i+\omega'_i)^m .\qedhere
  \end{split}
\end{equation*}
\end{proof}

\subsection{The image of the Harish--Chandra homomorphism}

We now consider the intersection of the subalgebras in
Proposition~\ref{prop:local}. In $(\omega_i+\omega'_i)^N$ the
coefficients of $\omega_i^j(\omega'_i)^{N-j}$ and
$\omega_i^{N-j}(\omega'_i)^j$ are equal. We will show that the
corresponding monomials are related by the simple reflection $\sigma_i$.

\begin{lemma}\label{lem:reflection}
Let
\begin{equation*}
  \begin{split}
    x=\sum_{\eta,\phi\in\Lambda}k_{\eta,\phi}\omega'_\eta\omega_\phi
    &\in\bigcap_{i=1}^n\{a\in\breve{U}^0\mid ae_i=e_i a\}[\omega_i+\omega'_i] .
  \end{split}
\end{equation*}
For any $(\eta,\phi)$ with $k_{\eta,\phi}\ne0$, set
$\zeta=(\eta+\phi)/2$ and $\lambda=(\eta-\phi)/2$. Then
$\zeta,\lambda\in\Lambda$, $(R+S)\zeta=0$ and for each $i$,
\begin{equation*}
  \begin{split}
    k_{\zeta+\lambda,\zeta-\lambda}
    &=k_{\zeta+\sigma_i(\lambda),\zeta-\sigma_i(\lambda)} .
  \end{split}
\end{equation*}
\end{lemma}

\begin{proof}
Fix $i$. Write $x=\sum_{N=0}^M a_N(\omega_i+\omega'_i)^N$, where
$a_N\in\breve{U}^0$ and $[e_i,a_N]=0$. For each monomial
$\omega'_{\eta'}\omega_{\phi'}$ occurring in $a_N$, we have
\begin{equation}\label{eq:binomial}
  \begin{split}
    \omega'_{\eta'}\omega_{\phi'}(\omega_i+\omega'_i)^N
    &=\sum_{j=0}^N\binom Nj\omega'_{\eta'+(N-j)\alpha_i}\omega_{\phi'+j\alpha_i} .
  \end{split}
\end{equation}
Since $[e_i,a_N]=0$, the triangular decomposition gives
$[e_i,\omega'_{\eta'}\omega_{\phi'}]=0$. Hence
\begin{equation*}
  \begin{split}
    1=\varrho^{\alpha_i}(\omega'_{\eta'}\omega_{\phi'})
    &=r^{\langle\alpha_i,\phi'\rangle-\langle\eta',\alpha_i\rangle}
      s^{\langle\alpha_i,\eta'\rangle-\langle\phi',\alpha_i\rangle}.
  \end{split}
\end{equation*}
Since $r$ and $s$ are algebraically independent, the exponents of $r$ and $s$
are both zero. By taking their difference and sum, respectively, we get
\begin{equation*}
  \begin{split}
    (\eta'-\phi',\alpha_i)&=0,\qquad
    \langle\alpha_i,\eta'+\phi'\rangle=\langle\eta'+\phi',\alpha_i\rangle .
  \end{split}
\end{equation*}
Now fix $(\eta,\phi)$ such that $k_{\eta,\phi}\ne0$. Consider any term
$\binom Nj\omega'_{\eta'+(N-j)\alpha_i}\omega_{\phi'+j\alpha_i}$
in~\eqref{eq:binomial} with monomial $\omega'_\eta\omega_\phi$. Then $\eta=\eta'+(N-j)\alpha_i$,
$\phi=\phi'+j\alpha_i$ and
\begin{equation*}
  \begin{split}
    \zeta&=\frac{\eta+\phi}{2}=\frac{\eta'+\phi'+N\alpha_i}{2},\qquad
    \lambda=\frac{\eta-\phi}{2}=\frac{\eta'-\phi'+(N-2j)\alpha_i}{2}.
  \end{split}
\end{equation*}
By the above identities and $(\alpha_i,\alpha_i^\vee)=2$, we have
\begin{equation*}
  \begin{split}
    \langle\alpha_i,\zeta\rangle-\langle\zeta,\alpha_i\rangle
    &=\tfrac12\bigl(\langle\alpha_i,\eta'+\phi'\rangle-\langle\eta'+\phi',\alpha_i\rangle\bigr)=0,\\
    (\lambda,\alpha_i^\vee)
    &=\tfrac12(\eta'-\phi',\alpha_i^\vee)+\tfrac{N-2j}{2}(\alpha_i,\alpha_i^\vee)=N-2j .
  \end{split}
\end{equation*}
Since $k_{\eta,\phi}\ne0$, for each $i$ there exist $\eta',\phi',N,j$
as above. Hence
$(\lambda,\alpha_i^\vee)\in\mathbb{Z}$ for all $i$. It follows that
$\lambda=\sum_i(\lambda,\alpha_i^\vee)\varpi_i\in\Lambda$ and
$\zeta=\eta-\lambda\in\Lambda$. Moreover,
$\langle\alpha_i,\zeta\rangle=\langle\zeta,\alpha_i\rangle$ for
all $i$, that is, $(R+S)\zeta=0$.

For each $i$, consider any term in~\eqref{eq:binomial} with monomial
$\omega'_\eta\omega_\phi$, say the one corresponding to $j$.
Set $m_i:=-(\lambda,\alpha_i^\vee)=2j-N$.
Then $\lambda+m_i\alpha_i=\sigma_i(\lambda)$.
In the same sum, the monomial corresponding to $N-j$ is given by
\begin{equation*}
  \begin{split}
    \omega'_{\eta'+j\alpha_i}\omega_{\phi'+(N-j)\alpha_i}
    &=\omega'_{\eta+(2j-N)\alpha_i}\omega_{\phi-(2j-N)\alpha_i}\\
    &=\omega'_{\zeta+\lambda+m_i\alpha_i}\omega_{\zeta-\lambda-m_i\alpha_i}
      =\omega'_{\zeta+\sigma_i(\lambda)}\omega_{\zeta-\sigma_i(\lambda)}.
  \end{split}
\end{equation*}
Since $\sigma_i^2=1$, the terms giving the two monomials correspond
to each other under $j\mapsto N-j$. As $\binom Nj=\binom N{N-j}$,
the two monomials have the same coefficient in each sum and hence in $x$.
\end{proof}

\begin{proposition}\label{prop:image}
For both even and odd ranks, we have
\begin{equation*}
  \begin{split}
    \breve\xi(Z(\breve{U}))
    &=\bigcap_{i=1}^n\{a\in\breve{U}^0\mid ae_i=e_i a\}[\omega_i+\omega'_i]\\
    &=\bigoplus_{\substack{\zeta\in\Lambda\\(R+S)\zeta=0}}
      \omega'_\zeta\omega_\zeta\,(\breve{U}^0_\flat)^W .
  \end{split}
\end{equation*}
\end{proposition}

\begin{proof}
By Proposition~\ref{prop:local}, $\breve\xi(Z(\breve{U}))$ is contained
in the above intersection. Let $x$ be an element of the intersection.
By Lemma~\ref{lem:reflection}, we can write $x$ as
\begin{equation*}
  \begin{split}
    x&=\sum_{\substack{\zeta\in\Lambda\\(R+S)\zeta=0}}\omega'_\zeta\omega_\zeta
      \sum_{\lambda\in\Lambda}k_{\zeta+\lambda,\zeta-\lambda}\omega'_\lambda\omega_{-\lambda}.
  \end{split}
\end{equation*}
For each $\zeta$, the second sum is invariant under all the simple
reflections by Lemma~\ref{lem:reflection}. Hence it is in
$(\breve{U}^0_\flat)^W$. Since $\eta+\phi=2\zeta$ for each monomial
$\omega'_\eta\omega_\phi$ corresponding to $\zeta$, the sum of the
subspaces $\omega'_\zeta\omega_\zeta(\breve{U}^0_\flat)^W$ is direct.

Conversely, let $\zeta\in\Lambda$ such that $(R+S)\zeta=0$.
For any $\mu\in\Lambda$, we have
\begin{equation*}
  \begin{split}
    \varrho^\mu(\omega'_\zeta\omega_\zeta)
    &=(rs)^{\langle\mu,\zeta\rangle-\langle\zeta,\mu\rangle}
     =(rs)^{-\mu^{\mathsf T}(R+S)\zeta}=1 .
  \end{split}
\end{equation*}
Taking $\mu=\alpha_i$ for $1\le i\le n$, we see that
$\omega'_\zeta\omega_\zeta$ commutes with all the generators of
$\breve{U}$. Taking $\mu=-\rho$, we get
$\breve\xi(\omega'_\zeta\omega_\zeta)=\omega'_\zeta\omega_\zeta$.
Since $(\breve{U}^0_\flat)^W\subseteq\breve\xi(Z(\breve{U}))$ by
\cite[Thm.~46]{HW},
we have
$\omega'_\zeta\omega_\zeta(\breve{U}^0_\flat)^W\subseteq
\breve\xi(Z(\breve{U}))$. This proves the proposition.
\end{proof}

When $n$ is even, $R+S$ is invertible.
Hence Proposition~\ref{prop:image} also gives
$\breve\xi(Z(\breve{U}))=(\breve{U}^0_\flat)^W$.

\subsection{The extra invertible central generator in odd rank}\label{subsec:extra}

When $n$ is odd, $R+S$ has corank one~\cite[Prop.~7]{HW}.
We determine a generator $\zeta_*$ of $\Lambda\cap\ker(R+S)$ such that
\begin{equation*}
  \begin{split}
    \ell\zeta_*&=\textstyle\sum_{i=1}^n v_i\alpha_i,\qquad
    z_*=\textstyle\prod_{i=1}^n(\omega'_i\omega_i)^{v_i}
       =(\omega'_{\zeta_*}\omega_{\zeta_*})^\ell
       \qquad\text{(see~\cite[Thms.~35 and~45]{HW})}.
  \end{split}
\end{equation*}
Set $\Gamma=\Lambda/Q$, $\bar\lambda=\lambda+Q$ and $v=(v_1,\ldots,v_n)^{\mathsf T}$.
For $E_7$, $R+S$ is obtained by deleting the first row and column of the matrix for $E_8$ in~\cite[p.~198]{HW}.

\begin{lemma}\label{lem:primitive}
For odd $n$, let $v$, $\zeta_*$ and $\ell$ be as in the table below.
Then $\Lambda\cap\ker(R+S)=\mathbb{Z}\zeta_*$ and $\bar\zeta_*$ has order $\ell$ in $\Gamma$.
The last column gives one choice of $j$ such that $v_j=1$.
\begin{center}
  \normalfont
  \renewcommand{\arraystretch}{1.27}
  \begin{tabular*}{\linewidth}{@{\extracolsep{\fill}}cccccc@{}}
    \hline
    Type & $v^{\mathsf T}$ & $\zeta_*$ & $\ell$ & $\Gamma$ & $j$\\
    \hline
    $A_n$ & $(1,0,\ldots,1,0,1)$ & $\tfrac12\sum_{i=1}^{(n+1)/2}\alpha_{2i-1}$
      & $2$ & $\mathbb{Z}/(n+1)\mathbb{Z}$ & $n$\\
    $B_n$ & $(1,0,\ldots,1,0,1)$ & $\tfrac12\sum_{i=1}^{(n+1)/2}\alpha_{2i-1}$
      & $2$ & $\mathbb{Z}/2\mathbb{Z}$ & $n$\\
    $C_n$ & $(2,0,\ldots,2,0,1)$ & $\sum_{i=1}^{(n-1)/2}\alpha_{2i-1}+\tfrac12\alpha_n$
      & $2$ & $\mathbb{Z}/2\mathbb{Z}$ & $n$\\
    $D_n$ & $(2,0,\ldots,2,-1,1)$
      & $\tfrac12\sum_{i=1}^{(n-1)/2}\alpha_{2i-1}+\tfrac14(\alpha_n-\alpha_{n-1})$
      & $4$ & $\mathbb{Z}/4\mathbb{Z}$ & $n$\\
    $E_7$ & $(1,0,1,0,1,0,0)$ & $\tfrac12(\alpha_1+\alpha_3+\alpha_5)$
      & $2$ & $\mathbb{Z}/2\mathbb{Z}$ & $1$\\
    \hline
  \end{tabular*}
\end{center}
\end{lemma}

\begin{proof}
The matrices in~\cite[pp.~197--198]{HW} give $(R+S)v=0$.
Since $\alpha_i=\sum_k c_{ki}\varpi_k$, we get $\zeta_*=\sum_i\tfrac{(Cv)_i}{\ell}\varpi_i$.
In each case $Cv\in\ell\mathbb{Z}^n$, with $(Cv)_1=\ell$ for $A_n,B_n,D_n,E_7$
and $(Cv)_n=\ell$ for $C_n$ (see~\cite[Tabs.~1 and~2]{HW}).
Thus $\zeta_*$ is primitive in $\Lambda$.
Since $\operatorname{corank}(R+S)=1$, we have
$\Lambda\cap\ker(R+S)=\mathbb{Z}\zeta_*$.

Since $v_j=1$, $k\zeta_*\in Q$ if and only if $\ell\mid k$.
Hence $\bar\zeta_*$ has order $\ell$.
For type $A_n$, $\bar\varpi_i=i\bar\varpi_1$ and $|\Gamma|=\det C=n+1$.
In all other cases $|\Gamma|=\det C=\ell$, so $\bar\zeta_*$ generates $\Gamma$.
\end{proof}

\begin{proof}[\normalfont\bfseries Proof of Theorem~\ref{thm:center}~\textup{(i)}]
By \cite[Prop.~47 and Thms.~48--50]{HW},
$(\breve{U}^0_\flat)^W$ is a polynomial algebra in
$\breve\xi(\mathfrak{z}_{\varpi_1}),\ldots,\breve\xi(\mathfrak{z}_{\varpi_n})$.
Hence $\mathfrak{z}_{\varpi_1},\ldots,\mathfrak{z}_{\varpi_n}$ are algebraically independent.
The case of even rank now follows from Theorem~\ref{thm:known}~\textup{(i)}.

Suppose $n$ is odd. By Proposition~\ref{prop:image} and Lemma~\ref{lem:primitive},
\begin{equation*}
  \begin{split}
    \breve\xi(Z(\breve{U}))
    &=\bigoplus_{m\in\mathbb{Z}} z_*^{m/\ell}(\breve{U}^0_\flat)^W .
  \end{split}
\end{equation*}
This gives the stated image of $\breve\xi$.
By the injectivity of $\breve\xi$~\cite[Thm.~43]{HW},
we obtain
\begin{equation*}
  \begin{split}
    \breve\xi\colon Z(\breve{U})&\xrightarrow{\ \sim\ }
    (\breve{U}^0_\flat)^W\otimes_{\mathbb{C}}
      \mathbb{C}[z_*^{1/\ell},z_*^{-1/\ell}] .
  \end{split}
\end{equation*}

The description of $Z(\breve{U})$ follows from
$\breve\xi(z_*^{\pm1/\ell})=z_*^{\pm1/\ell}$.
\end{proof}

\begin{remark}
In this remark we omit the modification for type $D_n$ in Definition~\ref{def:two}, taking
$\langle n-1,n\rangle=\langle n,n-1\rangle=0$.
The proofs of \cite[Lem.~42 and Thm.~43]{HW} apply since $R-S=C$ is invertible.
As in \cite[Sec.~6]{HW}, we obtain the central elements $\mathfrak{z}_{\varpi_i}$
with the Harish--Chandra images given in Section~\ref{subsec:two}.
Since the $Q$-bigraded deformation preserves weight multiplicities
(see \cite[Rem.~37 and the proof of Prop.~41]{HP}), these images still
generate $(\breve{U}^0_\flat)^W$. Hence Proposition~\ref{prop:image} holds.

It remains to find a $\mathbb{Z}$-basis of $\Lambda\cap\ker(R+S)$.

For $\zeta\in\Lambda$, write $\zeta=\sum_i x_i\alpha_i$ with $x_i\in\mathbb{Q}$.
Then $(R+S)\zeta=0$ if and only if
\begin{equation*}
  \begin{split}
    x_2=x_{n-2}&=0,\qquad x_{i+1}=x_{i-1}\quad(2\le i\le n-3),\qquad
    x_{n-1}+x_n=x_{n-3}.
  \end{split}
\end{equation*}
In this case, $(\zeta,\alpha_j^\vee)=2x_j\in\mathbb{Z}$ for $j=n-1,n$.

If $n$ is odd, set $\zeta_*=\varpi_{n-1}-\varpi_n
=\frac12(\alpha_{n-1}-\alpha_n)$.
Then $\zeta=2x_{n-1}\zeta_*$.
Hence $\Lambda\cap\ker(R+S)=\mathbb{Z}\zeta_*$ and
Theorem~\ref{thm:center}~\textup{(i)} holds with $\ell=2$ and
$z_*=(\omega'_{\zeta_*}\omega_{\zeta_*})^2$.

If $n$ is even, set
\begin{equation*}
  \begin{split}
    \zeta_j
      &=\sum_{i=1}^{n-2}(-1)^{i-1}\varpi_i+\varpi_j
       =\frac12\Bigl(\sum_{i=1}^{(n-2)/2}\alpha_{2i-1}+\alpha_j\Bigr)
       \qquad (j=n-1,n).
  \end{split}
\end{equation*}
Then $\zeta=2x_{n-1}\zeta_{n-1}+2x_n\zeta_n$.
Hence~$\Lambda\cap\ker(R+S)=\mathbb{Z}\zeta_{n-1}\oplus\mathbb{Z}\zeta_n$~and
\begin{equation*}
  \begin{split}
    Z(\breve{U})&=\mathbb{C}[\mathfrak{z}_{\varpi_1},\ldots,\mathfrak{z}_{\varpi_n}]
      \otimes_{\mathbb{C}}
      \mathbb{C}[(\omega'_{\zeta_{n-1}}\omega_{\zeta_{n-1}})^{\pm1},
                (\omega'_{\zeta_n}\omega_{\zeta_n})^{\pm1}].
  \end{split}
\end{equation*}
\end{remark}

\subsection{The center of \texorpdfstring{$U_{r,s}$}{U(r,s)} of root lattice type}\label{subsec:root}
For type $D_n$, we return to the Euler form in Definition~\ref{def:two}.
Write $U=U_{r,s}$. Set $M=\Lambda\cap\tfrac12 Q$, so that $M^+=M\cap\Lambda^+$.
Recall that $c_\zeta=\omega'_\zeta\omega_\zeta$ for $\zeta\in\Lambda$.
In odd rank, we have $c_{k\zeta_*}=z_*^{k/\ell}$ for $k\in\mathbb{Z}$.
To determine which central elements of $\breve{U}$ belong to $U$,
we consider the following $\Gamma\times\Gamma$-grading on $\breve{U}$.
\begin{equation*}
  \begin{split}
    \deg_\Gamma e_i&=\deg_\Gamma f_i=(0,0),\qquad
    \deg_\Gamma(\omega'_\eta\omega_\phi)=(\bar\eta,\bar\phi).
  \end{split}
\end{equation*}
Then $U$ is the homogeneous component of $\breve{U}$ of degree $(0,0)$.

Since $w\lambda-\lambda\in Q$ for all $w\in W$ and $\lambda\in\Lambda$,
each coset $\lambda+Q$ is $W$-stable. Thus
\begin{equation*}
  \begin{split}
    (\breve{U}^0_\flat)^W&=\bigoplus_{\bar\lambda\in\Gamma}B_{\bar\lambda}^W,
    \qquad\text{where}\quad
    B_{\bar\lambda}=\bigoplus_{\mu\in\lambda+Q}\mathbb{C}\omega'_\mu\omega_{-\mu}.
  \end{split}
\end{equation*}
Here $B_{\bar\lambda}$ is the homogeneous component of $\breve{U}^0_\flat$
of degree $(\bar\lambda,-\bar\lambda)$. In particular, $B_0=U^0_\flat$.
For $\lambda=\sum_i a_i\varpi_i\in\Lambda^+$, set
$\mathfrak{z}(\lambda)=\prod_i\mathfrak{z}_{\varpi_i}^{a_i}$.

\begin{lemma}\label{lem:root}
We have $Z(U)=Z(\breve{U})\cap U$ and
$\deg_\Gamma\mathfrak{z}(\lambda)=(\bar\lambda,-\bar\lambda)$.
\end{lemma}

\begin{proof}
With respect to the $Q$-grading, we have $Z(U)\subseteq U_0\subseteq\breve{U}_0$.
Hence each $z\in Z(U)$ commutes with $\omega_\mu,\omega'_\mu$ for all
$\mu\in\Lambda$. Thus $Z(U)=Z(\breve{U})\cap U$.

The center $Z(\breve{U})$ is a $\Gamma\times\Gamma$-graded subalgebra of
$\breve{U}$, and $\breve\xi$ preserves this grading.
Since all weights of $L(\varpi_i)$ belong to $\varpi_i+Q$, we have
$\breve\xi(\mathfrak{z}_{\varpi_i})\in B_{\bar\varpi_i}^W$.
By the injectivity of $\breve\xi$, $\mathfrak{z}_{\varpi_i}$ has degree
$(\bar\varpi_i,-\bar\varpi_i)$.
Hence $\deg_\Gamma\mathfrak{z}(\lambda)=\sum_i a_i(\bar\varpi_i,-\bar\varpi_i)=(\bar\lambda,-\bar\lambda)$.
\end{proof}

For type $A_1$ in Theorem~\ref{thm:known}, $z_*^{1/2}$ and $\mathfrak{z}_{\varpi_1}$
both have degree $(\bar\varpi_1,\bar\varpi_1)$. Their product has degree $(0,0)$
since $2\varpi_1=\alpha_1$. By~\cite[Ex.~44]{HW},
\begin{equation*}
  \begin{split}
    z_*^{1/2}\mathfrak{z}_{\varpi_1}&=(s-r)^2(rs)^{-1/2}\mathcal{C}_1\in U.
  \end{split}
\end{equation*}

For odd $n$, $(\ell/2)\bar\zeta_*$ is the unique element of order $2$ in $\Gamma$
by Lemma~\ref{lem:primitive}. Since
\begin{equation*}
  \begin{split}
    \frac{\ell}{2}\zeta_*&=\frac12\sum_{i=1}^n v_i\alpha_i,\qquad
    z_*^{1/2}=\omega'_{(\ell/2)\zeta_*}\omega_{(\ell/2)\zeta_*},
  \end{split}
\end{equation*}
it follows from Lemma~\ref{lem:root} that
\begin{equation*}
  \begin{split}
    z_*^{a/2}\mathfrak{z}(\lambda)\in U
    &\iff (\tfrac{a\ell}{2}\bar\zeta_*+\bar\lambda,\tfrac{a\ell}{2}\bar\zeta_*-\bar\lambda)=(0,0)\\
    &\iff \tfrac{a\ell}{2}\bar\zeta_*=\bar\lambda
    \qquad(a\in\mathbb{Z},\ \lambda\in\Lambda^+).
  \end{split}
\end{equation*}
Such an $a$ exists if and only if $\lambda\in M^+$.
We may then take $a=0$ if $\lambda\in\Psi$ and $a=1$ otherwise.
For a map $h\colon M^+\to\mathbb{Z}$, set
$Y_\lambda=z_*^{h(\lambda)/2}\mathfrak{z}(\lambda)$.
Here $Y_\lambda\in Z(U)$ if and only if $h(\lambda)\equiv a\pmod2$.
To realize $\mathbb{C}[M^+]$ as a subalgebra of $Z(U)$, we require
$Y_\lambda Y_\mu=Y_{\lambda+\mu}$. Then $h$ must be additive.

The equality $\bar\lambda=\tfrac{a\ell}{2}\bar\zeta_*$ gives
$\lambda-\tfrac{a\ell}{2}\zeta_*\in Q$ and hence $2\lambda-a\sum_i v_i\alpha_i\in 2Q$.
Writing $2\lambda=\sum_i b_i\alpha_i$, we get $b_i\equiv av_i\pmod2$.
Choose $j$ such that $v_j=1$ (see Lemma~\ref{lem:primitive}) and set $h(\lambda)=b_j$.
By construction, $h$ is additive and $h(\lambda)\equiv a\pmod2$.

\begin{theorem}\label{thm:root}
\textup{(i)} If $n$ is even, then $\{\mathfrak{z}(\lambda)\mid\lambda\in\Psi\}$
is a basis of $Z(U)$.

If $n$ is odd, then
$\{z_*^mY_\lambda\mid m\in\mathbb{Z},\ \lambda\in M^+\}$ is a basis of $Z(U)$.
In particular, $Z(U)$ is generated by $z_*^{\pm1}$ and the subalgebra
$\mathbb{C}[Y_\lambda\mid\lambda\in H]$ with defining ideal $I_H$ as in
Theorem~\ref{thm:one}~\textup{(i)}.

\smallskip
\noindent\textup{(ii)} We have an algebra isomorphism
\begin{equation*}
  \begin{split}
    \xi\colon Z(U)&\xrightarrow{\ \sim\ }
      \bigoplus_{\zeta\in M\cap\ker(R+S)}c_\zeta B_{\bar\zeta}^W.
  \end{split}
\end{equation*}
In particular, if $n$ is odd, then
\begin{equation*}
  \begin{split}
    \xi(Z(U))&=\bigoplus_{m\in\mathbb{Z}}
      z_*^m\bigl(B_0^W\oplus z_*^{1/2}B_{(\ell/2)\bar\zeta_*}^W\bigr).
  \end{split}
\end{equation*}
\end{theorem}

\begin{proof}[\normalfont\bfseries Proof of Theorems~\ref{thm:center}~\textup{(ii)} and~\ref{thm:root}]
If $n$ is even, Theorem~\ref{thm:known}~\textup{(i)} and Lemma~\ref{lem:root} give the stated basis of $Z(U)$.
In particular, $Z(U)\cong\mathbb{C}[\Psi]$.

\smallskip
\noindent Suppose $n$ is odd. Theorem~\ref{thm:center}~\textup{(i)} shows that
the elements $z_*^{k/\ell}\mathfrak{z}(\lambda)$, $k\in\mathbb{Z}$,
$\lambda\in\Lambda^+$, form a basis of $Z(\breve{U})$.
By Lemmas~\ref{lem:primitive} and~\ref{lem:root}, we have
\begin{subequations}
\setlength{\jot}{1pt}
\begin{align}
    z_*^{k/\ell}\mathfrak{z}(\lambda)\in U
    &\iff (k\bar\zeta_*+\bar\lambda,k\bar\zeta_*-\bar\lambda)=(0,0)\notag\\
    &\iff 2\bar\lambda=0,\quad k\bar\zeta_*=\bar\lambda\label{eq:root-degree}\\
    &\iff \lambda\in M^+,\quad
      (k-\tfrac{\ell}{2}h(\lambda))\bar\zeta_*=0\notag\\
    &\iff \lambda\in M^+,\quad
      \frac{k}{\ell}\in\mathbb{Z}+\frac{h(\lambda)}{2}
      =
      \begin{cases}
        \mathbb{Z} &\text{if }\bar\lambda=0,\\
        \mathbb{Z}+\tfrac12 &\text{if }\bar\lambda=(\ell/2)\bar\zeta_*.
      \end{cases}\label{eq:root-parity}
\end{align}
\end{subequations}
By Lemma~\ref{lem:root}, the monomials satisfying~\eqref{eq:root-degree}
form a basis of $Z(U)$. By~\eqref{eq:root-parity}, they are precisely
$z_*^mY_\lambda$ with $\lambda\in M^+$ and $m=k/\ell-h(\lambda)/2\in\mathbb{Z}$.

Since $h$ is additive, we have $Y_\lambda Y_\mu=Y_{\lambda+\mu}$ and hence
\begin{equation*}
  \begin{split}
    &\begin{array}{@{}ccccc@{}}
      Z(U) &\xrightarrow{\ \sim\ }&
        \mathbb{C}[M^+]\otimes_{\mathbb{C}}\mathbb{C}[z_*^{\pm1}]
        &\xrightarrow{\ \sim\ }& Z(U_q)\otimes_{\mathbb{C}}\mathbb{C}[z_*^{\pm1}]\\[3pt]
      z_*^mY_\lambda &\longmapsto& X^\lambda\otimes z_*^m
        &\longmapsto& C_{T(\lambda)}\otimes z_*^m,
    \end{array}
  \end{split}
\end{equation*}
where $\{X^\lambda\mid\lambda\in M^+\}$ is the standard basis of $\mathbb{C}[M^+]$
(see Theorem~\ref{thm:one}~\textup{(i)} for the second map).
This gives the stated generators and relations.

We now determine the image of $\xi$ for both even and odd ranks.
For $\zeta,\lambda\in\Lambda$, we have
$(\bar\zeta+\bar\lambda,\bar\zeta-\bar\lambda)=(0,0)$ if and only if
$\zeta\in M$ and $\bar\lambda=\bar\zeta$.
Since $\breve\xi$ is injective and preserves the $\Gamma\times\Gamma$-grading,
Lemma~\ref{lem:root} and Proposition~\ref{prop:image} give
\begin{equation*}
  \begin{split}
    \xi(Z(U))&=\breve\xi(Z(\breve{U})\cap U)
      =\breve\xi(Z(\breve{U}))\cap U^0\\
    &=\biggl(\bigoplus_{\zeta\in\Lambda\cap\ker(R+S)}
        c_\zeta(\breve{U}^0_\flat)^W\biggr)\cap U^0
      =\bigoplus_{\zeta\in M\cap\ker(R+S)}c_\zeta B_{\bar\zeta}^W.
  \end{split}
\end{equation*}
If $n$ is even, $R+S$ is invertible, so $\xi(Z(U))=B_0^W=(U^0_\flat)^W$.
If $n$ is odd, Lemma~\ref{lem:primitive} gives
\begin{equation*}
  \begin{split}
    M\cap\ker(R+S)&=\{k\zeta_*\mid k\in\mathbb{Z},\ \ell\mid 2k\}
       =\tfrac{\ell}{2}\mathbb{Z}\zeta_*.
  \end{split}
\end{equation*}
Thus
\begin{equation*}
  \begin{split}
    \xi(Z(U))&=\bigoplus_{k\in\mathbb{Z}}z_*^{k/2}B_{(k\ell/2)\bar\zeta_*}^W
      =\bigoplus_{m\in\mathbb{Z}}
      z_*^m\bigl(B_0^W\oplus z_*^{1/2}B_{(\ell/2)\bar\zeta_*}^W\bigr).
  \end{split}
\end{equation*}

The inclusion in Theorem~\ref{thm:known}~\textup{(ii)}
is strict since $0\ne\sum_{\mu\in W(\frac{\ell}{2}\zeta_*)}\omega'_\mu\omega_{-\mu}
\in B_{(\ell/2)\bar\zeta_*}^W$.
\end{proof}

For the minimal sets of generators of $\Psi$ and $M^+$,
see~\cite[Lem.~8]{CHW}
and~\cite[proofs of Lem.~3.5 and Thm.~4.4]{LXZ}, respectively,
with $M^+$ denoted by $\Psi$ in the latter.

\begin{example}\label{ex:rootA}
Recall that $Y_\lambda=z_*^{h(\lambda)/2}\mathfrak{z}(\lambda)$ for $\lambda\in M^+$.
For types $A_1$ and $A_3$, we have $\ell=2$ and write
$\chi_i=\breve\xi(\mathfrak{z}_{\varpi_i})=\sum_{\mu\in W\varpi_i}\omega'_\mu\omega_{-\mu}$
for $1\le i\le n$.

\noindent\textup{(i) Type $A_1$}. Here $\zeta_*=\varpi_1$, $M^+=\mathbb{Z}_{\ge0}\varpi_1$,
$H=\{\varpi_1\}$ and $h(\varpi_1)=1$.
\begin{equation*}
  \begin{split}
    &\setlength{\arraycolsep}{.18em}
    \begin{array}{@{}ccccr@{}c@{\;}c@{\;}c@{}l@{}}
      \toprule[.95pt]
      \mathbb{C}[X]\otimes_{\mathbb{C}}\mathbb{C}[z_*^{\pm1}]
        &\xleftarrow{\ \sim\ }& Z(U_{r,s}) &\xrightarrow[\sim]{\ \xi\ }&
        \displaystyle\bigoplus_{m\in\mathbb{Z}}
        z_*^m\bigl( & B_0^W &\oplus& z_*^{1/2} B_{\bar\varpi_1}^W & \bigr)\\
      \midrule
      1\otimes z_* &\longmapsfrom& z_*=\omega'_1\omega_1 &\longmapsto&
        & z_*\\[2pt]
      X\otimes 1 &\longmapsfrom& Y_{\varpi_1}=z_*^{1/2}\mathfrak{z}_{\varpi_1}=(s-r)^2(rs)^{-1/2}\mathcal{C}_1 &\longmapsto&
        && \multicolumn{3}{@{}r@{}}{z_*^{1/2}\chi_1=\omega_1+\omega'_1}\\
      \bottomrule[.95pt]
    \end{array}
  \end{split}
\end{equation*}
With $x=\omega_1+\omega'_1$, the inclusion in Theorem~\ref{thm:known}~\textup{(ii)} takes the form
\begin{equation*}
  \begin{split}
    (U^0_\flat)^W\otimes_{\mathbb{C}}\mathbb{C}[z_*^{\pm1}]
    &=\mathbb{C}[x^2,z_*^{\pm1}]\subsetneq\mathbb{C}[x,z_*^{\pm1}]=\xi(Z(U_{r,s})).
  \end{split}
\end{equation*}

\noindent\textup{(ii) Type $A_3$}. We have $\zeta_*=(\alpha_1+\alpha_3)/2$ and
$\varpi_2=\zeta_*+\alpha_2$, so $\bar\zeta_*=\bar\varpi_2$.
For $\lambda=\sum_i a_i\varpi_i\in\Lambda^+$, we have $\lambda\in M^+$ if and only if
$a_1+a_3$ is even. Taking $j=3$, we get $h(\lambda)=(a_1+2a_2+3a_3)/2$ for $\lambda\in M^+$.
For the minimal set $H$ of generators of $M^+$, we have
\begin{equation*}
  \begin{split}
    H&=\{2\varpi_1,\varpi_2,2\varpi_3,\varpi_1+\varpi_3\}.
  \end{split}
\end{equation*}
By Theorem~\ref{thm:root} and~\cite[Ex.~4.9]{LXZ},
we have the following algebra isomorphisms.
\begin{equation*}
  \begin{split}
    &\setlength{\arraycolsep}{.24em}
    \begin{array}{@{}ccr@{}lcr@{}c@{\;}c@{\;}c@{}l@{}}
      \toprule[.95pt]
      \displaystyle\frac{\mathbb{C}[X_1,\ldots,X_4]}{(X_1X_3-X_4^2)}
        \otimes_{\mathbb{C}}\mathbb{C}[z_*^{\pm1}]
        &\xleftarrow{\ \sim\ }& \multicolumn{2}{c}{Z(U_{r,s})} &\xrightarrow[\sim]{\ \xi\ }&
        \displaystyle\bigoplus_{m\in\mathbb{Z}}
        z_*^m\bigl( & B_0^W &\oplus& z_*^{1/2} B_{\bar\varpi_2}^W & \bigr)\\
      \midrule
      1\otimes z_* &\longmapsfrom& z_*&{}=(\omega'_1\omega_1)(\omega'_3\omega_3) &\longmapsto&
        & z_*\\[2pt]
      X_1\otimes 1 &\longmapsfrom& u_1&{}=Y_{2\varpi_1}=z_*^{1/2}\mathfrak{z}_{\varpi_1}^2 &\longmapsto&
        &&& z_*^{1/2}\chi_1^2\\[2pt]
      X_2\otimes 1 &\longmapsfrom& u_2&{}=Y_{\varpi_2}=z_*^{1/2}\mathfrak{z}_{\varpi_2} &\longmapsto&
        &&& z_*^{1/2}\chi_2\\[2pt]
      X_3\otimes 1 &\longmapsfrom& u_3&{}=Y_{2\varpi_3}=z_*^{3/2}\mathfrak{z}_{\varpi_3}^2 &\longmapsto&
        &&& z_*^{3/2}\chi_3^2\\[2pt]
      X_4\otimes 1 &\longmapsfrom& u_4&{}=Y_{\varpi_1+\varpi_3}=z_*\mathfrak{z}_{\varpi_1}\mathfrak{z}_{\varpi_3} &\longmapsto&
        & z_*\chi_1\chi_3\\
      \bottomrule[.95pt]
    \end{array}
  \end{split}
\end{equation*}
\end{example}

\section{The centers at \texorpdfstring{$(q,q^{-1})$}{(q,q inverse)} and invertible central elements}\label{sec:double}

In this section we study the centers of two-parameter quantum groups
with doubled Cartan parts (see Definition~\ref{def:two})
at $(q,q^{-1})$, which represents the generic point of the smooth hyperbola
$rs=1$ over $\mathbb{Q}$. At these parameters every $c_\zeta$ becomes central.
We first consider $\breve{U}_{q,q^{-1}}$ of weight lattice type and then
$U_{q,q^{-1}}$ of root lattice type.

\subsection{The canonical homomorphism and its fibers}
Define the canonical homomorphism $p\colon\breve{U}_{q,q^{-1}}\to\breve{U}_q$ by
\begin{equation*}
  \begin{split}
    p(e_i)&=E_i,\qquad p(f_i)=F_i,\qquad
    p(\omega_\lambda)=K_\lambda,\qquad p(\omega'_\lambda)=K_{-\lambda}.
  \end{split}
\end{equation*}
Then $p(U_{q,q^{-1}})=U_q$ and
\begin{equation*}
  \begin{split}
    \varrho^\mu(\omega'_\eta\omega_\phi)
      &=q^{(\mu,\phi-\eta)},\qquad
    [e_i,f_j]=\delta_{ij}\frac{\omega_i-\omega'_i}{q_i-q_i^{-1}} .
  \end{split}
\end{equation*}
As in Section~\ref{subsec:root}, write $c_\lambda=\omega'_\lambda\omega_\lambda$ for $\lambda\in\Lambda$
and write $c_i=c_{\alpha_i}=\omega'_i\omega_i$.
Since $\varrho^{\alpha_i}(c_\lambda)=1$ for all $i$, $c_\lambda$ is an
invertible central element of $\breve{U}_{q,q^{-1}}$.
By the defining relations, $\ker p$ is the ideal generated by
$c_\lambda-1$, $\lambda\in\Lambda$.
The $\Lambda$-grading on $\breve{U}_{q,q^{-1}}$ introduced in Section~\ref{subsec:noniso} is given by
\begin{equation*}
  \begin{split}
    \deg_1 e_i&=\alpha_i,\qquad \deg_1 f_i=0,\qquad
    \deg_1\omega_\lambda=\deg_1\omega'_\lambda=\lambda .
  \end{split}
\end{equation*}
Since $\deg_1 c_\lambda=2\lambda$, $\breve{U}_q$ inherits a $\Lambda/2\Lambda$-grading
$\overline{\deg}_1$ with $\overline{\deg}_1 K_\delta=\bar\delta$.
In this subsection and the next, $\bar\delta$ denotes $\delta+2\Lambda$.
Let $\breve{U}_{q,q^{-1}}^{[\delta]}$ and $\breve{U}_q^{[\bar\delta]}$ denote
the corresponding homogeneous components, respectively.
For a graded algebra $A$, we write $Z(A)^{[\gamma]}=Z(A)\cap A^{[\gamma]}$.

For $x\in\breve{U}_q$, consider the fiber $p^{-1}(x)$. Since $p(c_\lambda)=1$,
multiplication by $c_\lambda$ preserves each fiber and shifts the degree
by $2\lambda$. As the following lemma shows, for $x\in\breve{U}_q^{[\bar\delta]}$,
the fiber $p^{-1}(x)$ meets each homogeneous component
$\breve{U}_{q,q^{-1}}^{[\delta+2\lambda]}$, $\lambda\in\Lambda$, in exactly one point.
\begin{equation*}
  \begin{tikzcd}[ampersand replacement=\&,column sep=5em,row sep=2.6em]
    \breve{U}_{q,q^{-1}}^{[\delta-2\lambda]}
      \arrow[r,"{\cdot\,c_\lambda}"]
      \arrow[dr,"p"',"\sim"]
    \& \breve{U}_{q,q^{-1}}^{[\delta]}
      \arrow[r,"{\cdot\,c_\lambda}"]
      \arrow[d,"p", "\sim"']
    \& \breve{U}_{q,q^{-1}}^{[\delta+2\lambda]}
      \arrow[dl,"p","\sim"']\\
    \& \breve{U}_q^{[\bar\delta]} \&
  \end{tikzcd}
\end{equation*}

\begin{lemma}\label{lem:quotient}
For any $\delta\in\Lambda$, $p$ induces the following vector space isomorphisms.
\begin{equation*}
  \begin{split}
    \breve{U}_{q,q^{-1}}^{[\delta]}&\xrightarrow[\sim]{\ p^{[\delta]}\ }\breve{U}_q^{[\bar\delta]},\qquad
    Z(\breve{U}_{q,q^{-1}})^{[\delta]}\xrightarrow[\sim]{\ p^{[\delta]}\ }Z(\breve{U}_q)^{[\bar\delta]}.
  \end{split}
\end{equation*}
In particular, $p^{[0]}$ is an algebra isomorphism in both cases.
\end{lemma}

\begin{proof}
For $u\in\breve{U}_{q,q^{-1}}$, denote by $u^{[\gamma]}$ its homogeneous
component of degree $\gamma$. Define
\begin{equation*}
  \begin{split}
    T_\delta(u)&=\sum\nolimits_{\lambda\in\Lambda}c_{-\lambda}u^{[\delta+2\lambda]}
      \in\breve{U}_{q,q^{-1}}^{[\delta]} .
  \end{split}
\end{equation*}
Then for any $\mu\in\Lambda$, we have
\begin{equation*}
  \begin{split}
    T_\delta(c_\mu u)&=\sum\nolimits_{\lambda\in\Lambda}
       c_{\mu-\lambda}u^{[\delta+2(\lambda-\mu)]}=T_\delta(u) .
  \end{split}
\end{equation*}
Thus $\ker p\subseteq\ker T_\delta$, so $T_\delta$ is constant on each fiber of $p$.
Since $p(c_\lambda)=1$, we have
\begin{equation*}
  \begin{split}
    p(T_\delta(u))&=\sum\nolimits_{\lambda\in\Lambda}
      p(u^{[\delta+2\lambda]})=p(u)^{[\bar\delta]} .
  \end{split}
\end{equation*}
In particular, $p(T_\delta(u))=p(u)$ for $p(u)\in\breve{U}_q^{[\bar\delta]}$.
Since $T_\delta(u)=u$ for $u\in\breve{U}_{q,q^{-1}}^{[\delta]}$,
the map $p(u)\mapsto T_\delta(u)$ is the inverse of $p^{[\delta]}$.

For $z\in\breve{U}_{q,q^{-1}}^{[\delta]}$ and any homogeneous generator $a$, we have
$[z,a]\in\breve{U}_{q,q^{-1}}^{[\delta+\deg_1 a]}$.
By the first isomorphism in degree $\delta+\deg_1 a$, $[z,a]=0$ if and only if $[p(z),p(a)]=0$.
Hence $z$ is central if and only if $p(z)$ is central.
\end{proof}

For each $\delta\in\Lambda$, let $s_\delta=(p^{[\delta]})^{-1}$ be the linear
section of $p$ on $\breve{U}_q^{[\bar\delta]}$ with image $\breve{U}_{q,q^{-1}}^{[\delta]}$.
For $x\in\breve{U}_q^{[\bar\delta]}$, $s_\delta(x)$ is the unique element of
degree $\delta$ in $p^{-1}(x)$. Hence
\begin{equation*}
  \begin{split}
    s_{\delta+2\lambda}(x)&=c_\lambda s_\delta(x),\qquad\lambda\in\Lambda .
  \end{split}
\end{equation*}
If $x\ne0$, every homogeneous element in $p^{-1}(x)$ has degree in
$\delta+2\Lambda$. Hence these elements form a single orbit under
multiplication by the $c_\lambda$, that is,
\begin{equation*}
  \begin{split}
    p^{-1}(x)\cap\bigcup_{\gamma\in\Lambda}\breve{U}_{q,q^{-1}}^{[\gamma]}
      &=\{c_\lambda s_\delta(x)\mid\lambda\in\Lambda\}.
  \end{split}
\end{equation*}

\begin{remark}\label{rem:fourier}
Let $G=\Lambda/2\Lambda$. The character group
$\widehat G=\operatorname{Hom}(G,\{\pm1\})$ acts on $\breve{U}_q$
by $\theta\cdot x=\theta(\bar\gamma)x$
for $x\in\breve{U}_q^{[\bar\gamma]}$.
By the orthogonality relations for characters, the Fourier projection
onto $\breve{U}_q^{[\bar\delta]}$ is given by
\begin{equation*}
  \begin{split}
    \operatorname{pr}_{\bar\delta}(x)&=\frac{1}{2^n}\sum\nolimits_{\theta\in\widehat G}
      \theta(\bar\delta)^{-1}\,\theta\cdot x
      =x^{[\bar\delta]},\qquad x\in\breve{U}_q .
  \end{split}
\end{equation*}
By the proof of Lemma~\ref{lem:quotient}, $T_\delta(u)$ is the unique element of
degree $\delta$ in the fiber over $\operatorname{pr}_{\bar\delta}(p(u))$.
Thus $T_\delta$ is a lift of the Fourier projection $\operatorname{pr}_{\bar\delta}$, that is,
\begin{equation*}
  \begin{split}
    T_\delta&=s_\delta\circ\operatorname{pr}_{\bar\delta}\circ p .
  \end{split}
\end{equation*}
\end{remark}

\subsection{The Harish--Chandra isomorphism}
As in Section~\ref{sec:odd},
$Z(\breve{U}_{q,q^{-1}})\subseteq(\breve{U}_{q,q^{-1}})_0$
with respect to $\deg_Q$, and the canonical projection
$\pi\colon(\breve{U}_{q,q^{-1}})_0\to\breve{U}^0_{q,q^{-1}}$ is an algebra homomorphism.
The Harish--Chandra homomorphism is given by
\begin{equation*}
  \begin{split}
    \breve\xi_{q,q^{-1}}&=\gamma_{-\rho}\circ\pi|_{Z(\breve{U}_{q,q^{-1}})},\qquad
    \gamma_{-\rho}(\omega'_\eta\omega_\phi)
      =q^{-(\rho,\phi-\eta)}\omega'_\eta\omega_\phi .
  \end{split}
\end{equation*}

\noindent The Weyl group $W$ acts on
$\breve{U}^0_{q,q^{-1},\flat}=\bigoplus_{\lambda\in\Lambda}
\mathbb{C}\omega'_\lambda\omega_{-\lambda}$
by $w(\omega'_\lambda\omega_{-\lambda})=\omega'_{w\lambda}\omega_{-w\lambda}$.

\begin{theorem}\label{thm:double}
\textup{(i)} For $1\le i\le n$, there exists a unique $\mathfrak{z}_{\varpi_i}^{(q)}\in Z(\breve{U}_{q,q^{-1}})^{[0]}$
such that $p(\mathfrak{z}_{\varpi_i}^{(q)})=C_{L_q(\varpi_i)}$. We have
\begin{equation*}
  \begin{split}
    Z(\breve{U}_{q,q^{-1}})
       &=\mathbb{C}\bigl[\mathfrak{z}_{\varpi_1}^{(q)},\ldots,\mathfrak{z}_{\varpi_n}^{(q)}\bigr]
         \otimes_{\mathbb{C}}
         \mathbb{C}[c_{\varpi_1}^{\pm1},\ldots,c_{\varpi_n}^{\pm1}],
  \end{split}
\end{equation*}
where the $2n$ generators are algebraically independent.

\smallskip
\noindent\textup{(ii)} We have an algebra isomorphism
\begin{equation*}
  \begin{split}
    \breve\xi_{q,q^{-1}}\colon Z(\breve{U}_{q,q^{-1}})
       &\xrightarrow{\ \sim\ }(\breve{U}^0_{q,q^{-1},\flat})^W
         \otimes_{\mathbb{C}}
         \mathbb{C}[c_{\varpi_1}^{\pm1},\ldots,c_{\varpi_n}^{\pm1}],
  \end{split}
\end{equation*}
and
\begin{equation*}
  \begin{split}
    \breve\xi_{q,q^{-1}}\bigl(\mathfrak{z}_{\varpi_i}^{(q)}\bigr)
       &=\sum_{\mu\in\Lambda}\bigl(\dim L_q(\varpi_i)_\mu\bigr)
                         \omega'_\mu\omega_{-\mu}.
  \end{split}
\end{equation*}
\end{theorem}

\begin{proof}
\textup{(i)} The centers $Z(\breve{U}_{q,q^{-1}})$ and $Z(\breve{U}_q)$ are
$\Lambda$-graded and $\Lambda/2\Lambda$-graded, respectively.
Indeed, write $z\in Z(\breve{U}_{q,q^{-1}})$ as
$z=\sum_{\delta\in\Lambda}z^{[\delta]}$. For each homogeneous generator $a$, we have
\begin{equation*}
  \begin{split}
    0=[z,a]&=\sum_{\delta\in\Lambda}[z^{[\delta]},a],\qquad
    [z^{[\delta]},a]\in\breve{U}_{q,q^{-1}}^{[\delta+\deg_1 a]} .
  \end{split}
\end{equation*}
Hence $[z^{[\delta]},a]=0$ for all $\delta$, so each $z^{[\delta]}$ is central.
The same argument applies to $\breve{U}_q$ with respect to $\overline{\deg}_1$.

For each $\delta\in\Lambda$, the projections onto the Cartan parts satisfy
\begin{equation*}
  \begin{split}
    \pi\bigl((\breve{U}_{q,q^{-1}})_0^{[\delta]}\bigr)
      &\subseteq(\breve{U}^0_{q,q^{-1}})^{[\delta]},\qquad
    \pi\bigl((\breve{U}_q)_0^{[\bar\delta]}\bigr)
      \subseteq(\breve{U}_q^0)^{[\bar\delta]}.
  \end{split}
\end{equation*}
Thus $\breve\xi_{q,q^{-1}}$ and $\breve\xi_q$ preserve $\deg_1$ and
$\overline{\deg}_1$, respectively.
By Theorem~\ref{thm:one}~\textup{(ii)},
\begin{equation*}
  \begin{split}
    \breve\xi_q(Z(\breve{U}_q))&=(\breve{U}^0_{q,\mathrm{ev}})^W
      \subseteq\breve{U}_q^{[\bar 0]},
  \end{split}
\end{equation*}
since $\overline{\deg}_1 K_{-2\lambda}=\bar 0$ for all
$\lambda\in\Lambda$. Hence for each $\bar\delta\ne\bar 0$, we have
\begin{equation*}
  \begin{split}
    \breve\xi_q\bigl(Z(\breve{U}_q)^{[\bar\delta]}\bigr)
      &\subseteq\breve{U}_q^{[\bar\delta]}\cap\breve{U}_q^{[\bar 0]}=0.
  \end{split}
\end{equation*}
The injectivity of $\breve\xi_q$ now gives
$Z(\breve{U}_q)=Z(\breve{U}_q)^{[\bar 0]}$.
By Lemma~\ref{lem:quotient}, the homogeneous elements in the fiber over
any nonzero $x\in Z(\breve{U}_q)$ are precisely the central elements
$c_\zeta s_0(x)$, $\zeta\in\Lambda$. Thus
\begin{equation*}
  \begin{split}
    Z(\breve{U}_{q,q^{-1}})^{[\delta]}&=
    \begin{cases}
      c_\zeta Z(\breve{U}_{q,q^{-1}})^{[0]} &\text{if }\delta=2\zeta,\ \zeta\in\Lambda,\\
      0 &\text{if }\delta\notin 2\Lambda.
    \end{cases}
  \end{split}
\end{equation*}
In particular, $p^{[0]}\colon Z(\breve{U}_{q,q^{-1}})^{[0]}\xrightarrow{\sim}Z(\breve{U}_q)$
is an algebra isomorphism. Set
\begin{equation*}
  \begin{split}
    \mathfrak{z}_{\varpi_i}^{(q)}&=s_0(C_{L_q(\varpi_i)}),\qquad 1\le i\le n.
  \end{split}
\end{equation*}
It follows from Theorem~\ref{thm:one}~\textup{(ii)} that $Z(\breve{U}_{q,q^{-1}})^{[0]}
=\mathbb{C}\bigl[\mathfrak{z}_{\varpi_1}^{(q)},\ldots,\mathfrak{z}_{\varpi_n}^{(q)}\bigr]$.

Thus
\begin{equation*}
  \begin{split}
    Z(\breve{U}_{q,q^{-1}})
      &=\bigoplus_{\zeta\in\Lambda}c_\zeta Z(\breve{U}_{q,q^{-1}})^{[0]}
       =\mathbb{C}\bigl[\mathfrak{z}_{\varpi_1}^{(q)},\ldots,\mathfrak{z}_{\varpi_n}^{(q)}\bigr]\otimes_{\mathbb{C}}
         \mathbb{C}[c_{\varpi_1}^{\pm1},\ldots,c_{\varpi_n}^{\pm1}].
  \end{split}
\end{equation*}

Identifying the first factor with $Z(\breve{U}_q)$ via $p^{[0]}$,
we have $c_\zeta s_0(x)\leftrightarrow x\otimes c_\zeta$ for
$x\in Z(\breve{U}_q)$ and $\zeta\in\Lambda$.
Thus the restriction of $p$ to the center corresponds to
$\operatorname{id}\otimes\varepsilon$, where $\varepsilon(c_\zeta)=1$.

\smallskip
\noindent\textup{(ii)} Note that
$(\breve{U}^0_{q,q^{-1}})^{[0]}=\breve{U}^0_{q,q^{-1},\flat}$ and
$(\breve{U}_q^0)^{[\bar 0]}=\breve{U}^0_{q,\mathrm{ev}}$.
The restriction $p_\flat\colon\breve{U}^0_{q,q^{-1},\flat}\to\breve{U}^0_{q,\mathrm{ev}}$,
$\omega'_\lambda\omega_{-\lambda}\mapsto K_{-2\lambda}$, is a $W$-equivariant algebra isomorphism.
On $Z(\breve{U}_{q,q^{-1}})^{[0]}$, we have
$p_\flat\circ\breve\xi_{q,q^{-1}}=\breve\xi_q\circ p^{[0]}$
by definition. Thus $\breve\xi_{q,q^{-1}}$ maps this component into
$(\breve{U}^0_{q,q^{-1},\flat})^W$ by Theorem~\ref{thm:one}~\textup{(ii)},
and the following diagram commutes.
\begin{equation*}
    \begin{tikzcd}[ampersand replacement=\&,column sep=6em,row sep=1.8em]
    Z(\breve{U}_{q,q^{-1}})^{[0]}
      \arrow[r,"\breve\xi_{q,q^{-1}}"] \arrow[d,"p^{[0]}"',"\sim"]
      \& (\breve{U}^0_{q,q^{-1},\flat})^W \arrow[d,"p_\flat","\sim"'] \\
    Z(\breve{U}_q)^{[\bar 0]} \arrow[r,"\breve\xi_q"',"\sim"]
      \& (\breve{U}^0_{q,\mathrm{ev}})^W
  \end{tikzcd}
\end{equation*}
Hence the upper horizontal map is also an isomorphism.
Since $\breve\xi_{q,q^{-1}}(c_\zeta)=c_\zeta$, we obtain
\begin{equation*}
  \begin{split}
    \breve\xi_{q,q^{-1}}\colon Z(\breve{U}_{q,q^{-1}})
      &\xrightarrow{\ \sim\ }\bigoplus_{\zeta\in\Lambda}
        c_\zeta(\breve{U}^0_{q,q^{-1},\flat})^W
       =(\breve{U}^0_{q,q^{-1},\flat})^W\otimes_{\mathbb{C}}
         \mathbb{C}[c_{\varpi_1}^{\pm1},\ldots,c_{\varpi_n}^{\pm1}].
  \end{split}
\end{equation*}
Finally, by the diagram and the definition of $C_{L_q(\varpi_i)}$, we have
\begin{equation*}
  \begin{split}
    \breve\xi_{q,q^{-1}}\bigl(\mathfrak{z}_{\varpi_i}^{(q)}\bigr)
      &=p_\flat^{-1}\bigl(\breve\xi_q(C_{L_q(\varpi_i)})\bigr)
       =\sum_{\mu\in\Lambda}\bigl(\dim L_q(\varpi_i)_\mu\bigr)
          \omega'_\mu\omega_{-\mu} .\qedhere
  \end{split}
\end{equation*}
\end{proof}

\begin{remark}\label{rem:traceconstruction}
Theorem~\ref{thm:double} can also be proved by the arguments in
\cite{HW} and Section~\ref{sec:odd}. At $(q,q^{-1})$, we have
$\langle\omega'_\eta,\omega_\phi\rangle=q^{(\eta,\phi)}$, and the pairing
between the negative and positive parts remains nondegenerate.
Thus the proofs of \cite[Lem.~42 and Thm.~43]{HW} and the construction
of central elements by quantum traces in \cite[Sec.~6]{HW} apply without change.
In the proof of Lemma~\ref{lem:reflection}, the commutation condition
$[e_i,\omega'_{\eta'}\omega_{\phi'}]=0$ now reduces to
$(\eta'-\phi',\alpha_i)=0$. Thus the condition $(R+S)\zeta=0$ is no
longer required, and $\zeta$ ranges over all of $\Lambda$.
The rest of the proof of Proposition~\ref{prop:image} applies accordingly.
The central elements obtained from the quantum traces on $L_q(\varpi_i)$
have the same Harish--Chandra images as $\mathfrak{z}_{\varpi_i}^{(q)}$
and hence coincide with them by Theorem~\ref{thm:double}~\textup{(ii)}.
\end{remark}

\subsection{The center of \texorpdfstring{$U_{q,q^{-1}}$}{U(q,q inverse)} of root lattice type}\label{subsec:rootdouble}
In this subsection, we return to the $\Gamma\times\Gamma$-grading of
Section~\ref{subsec:root}, with $\bar\lambda=\lambda+Q\in\Gamma=\Lambda/Q$. Then
\begin{equation*}
  \begin{split}
    (\breve{U}^0_{q,q^{-1},\flat})^W
    &=\bigoplus_{\bar\lambda\in\Gamma}\bigl(B_{\bar\lambda}^{(q)}\bigr)^W,
    \qquad\text{where}\quad
    B_{\bar\lambda}^{(q)}=\bigoplus_{\mu\in\lambda+Q}\mathbb{C}\omega'_\mu\omega_{-\mu}.
  \end{split}
\end{equation*}
Here $B_{\bar\lambda}^{(q)}$ is the homogeneous component of
$\breve{U}^0_{q,q^{-1},\flat}$ of degree $(\bar\lambda,-\bar\lambda)$.
For $\lambda=\sum_i a_i\varpi_i\in\Lambda^+$, set
$\mathfrak{z}^{(q)}(\lambda)=\prod_i(\mathfrak{z}_{\varpi_i}^{(q)})^{a_i}$.
Since all weights of $L_q(\varpi_i)$ belong to $\varpi_i+Q$, we have
$\breve\xi_{q,q^{-1}}(\mathfrak{z}_{\varpi_i}^{(q)})\in(B_{\bar\varpi_i}^{(q)})^W$
by Theorem~\ref{thm:double}~\textup{(ii)}.
The injectivity of the
$\Gamma\times\Gamma$-graded homomorphism $\breve\xi_{q,q^{-1}}$ gives
\begin{equation*}
  \begin{split}
    \deg_\Gamma\mathfrak{z}^{(q)}(\lambda)&=(\bar\lambda,-\bar\lambda).
  \end{split}
\end{equation*}
By Remark~\ref{rem:traceconstruction}, we may take $\zeta=\lambda$. Then
\begin{equation*}
  \begin{split}
    \deg_\Gamma\bigl(c_\lambda\mathfrak{z}^{(q)}(\lambda)\bigr)
    &=(\bar\lambda,\bar\lambda)+(\bar\lambda,-\bar\lambda)=(2\bar\lambda,0).
  \end{split}
\end{equation*}
Thus $c_\lambda\mathfrak{z}^{(q)}(\lambda)\in U_{q,q^{-1}}$ if and only if
$\lambda\in M^+$. For such $\lambda$, Theorem~\ref{thm:double}~\textup{(i)} gives
\begin{equation*}
  \begin{split}
    p(\mathfrak{z}^{(q)}(\lambda))&=\prod_i C_{L_q(\varpi_i)}^{a_i}=C_{T(\lambda)}.
  \end{split}
\end{equation*}
Hence $\mathfrak{z}^{(q)}(\lambda)=s_0(C_{T(\lambda)})$. In the same fiber we take
the lift of degree $2\lambda$, namely
\begin{equation*}
  \begin{split}
    Y_\lambda^{(q)}&=c_\lambda\mathfrak{z}^{(q)}(\lambda)=s_{2\lambda}(C_{T(\lambda)}).
  \end{split}
\end{equation*}

\begin{theorem}\label{thm:rootdouble}
\textup{(i)} We have
\begin{equation*}
  \begin{split}
    Z(U_{q,q^{-1}})
      &=\mathbb{C}[Y_\lambda^{(q)}\mid\lambda\in H]\otimes_{\mathbb{C}}
        \mathbb{C}[c_1^{\pm1},\ldots,c_n^{\pm1}].
  \end{split}
\end{equation*}
Moreover,
\begin{equation*}
  \begin{split}
    p\colon\mathbb{C}[Y_\lambda^{(q)}\mid\lambda\in H]
      &\xrightarrow{\ \sim\ }Z(U_q),\\
    Y_\lambda^{(q)}&\longmapsto C_{T(\lambda)},\qquad
      \deg_1 Y_\lambda^{(q)}=2\lambda,\quad \lambda\in M^+.
  \end{split}
\end{equation*}

\smallskip
\noindent\textup{(ii)} The restriction of $\breve\xi_{q,q^{-1}}$ gives an algebra isomorphism
\begin{equation*}
  \begin{split}
    \xi_{q,q^{-1}}\colon Z(U_{q,q^{-1}})
       &\xrightarrow{\ \sim\ }\bigoplus_{\zeta\in M}
        c_\zeta\bigl(B_{\bar\zeta}^{(q)}\bigr)^W .
  \end{split}
\end{equation*}
\end{theorem}

\begin{proof}
\textup{(i)} As in the proof of Lemma~\ref{lem:root}, $Z(U_{q,q^{-1}})=Z(\breve{U}_{q,q^{-1}})\cap U_{q,q^{-1}}$.
For $\zeta,\lambda\in\Lambda$, we have
\begin{equation*}
  \begin{split}
    (\bar\zeta+\bar\lambda,\bar\zeta-\bar\lambda)=(0,0)
    &\iff 2\lambda\in Q,\quad \zeta\in\lambda+Q\\
    &\iff 2\zeta\in Q,\quad \bar\lambda=\bar\zeta.
  \end{split}
\end{equation*}
By Theorem~\ref{thm:double}~\textup{(i)}, the monomials
$c_\zeta\mathfrak{z}^{(q)}(\lambda)$, $\zeta\in\Lambda$, $\lambda\in\Lambda^+$,
form a homogeneous basis of $Z(\breve{U}_{q,q^{-1}})$.
The above equivalences show that the following monomials form a basis of $Z(U_{q,q^{-1}})$.
\begin{equation*}
  \begin{split}
    c_{\lambda+\beta}\mathfrak{z}^{(q)}(\lambda)&=c_\beta Y_\lambda^{(q)},
    \qquad \lambda\in M^+,\quad\beta\in Q.
  \end{split}
\end{equation*}
Since $H$ generates $M^+$ and
$Y_\lambda^{(q)}Y_\mu^{(q)}=Y_{\lambda+\mu}^{(q)}$, we obtain the stated tensor product.
The stated isomorphism follows from $p(Y_\lambda^{(q)})=C_{T(\lambda)}$
and Theorem~\ref{thm:one}~\textup{(i)}.

\smallskip
\noindent\textup{(ii)} This follows immediately from Theorem~\ref{thm:double}~\textup{(ii)}
by taking the homogeneous component of degree $(0,0)$.
\end{proof}

\begin{remark}\label{rem:comparison}
In each of the four Harish--Chandra images, the factor
$c_\zeta=\omega'_\zeta\omega_\zeta$ is an invertible central element
of the corresponding quantum group of weight lattice type.
For both sets of parameters, passing from the weight lattice to the root
lattice imposes the same condition $2\zeta\in Q$, that is, $\zeta\in M=\Lambda\cap\tfrac12 Q$. By Remark~\ref{rem:traceconstruction},
the condition $(R+S)\zeta=0$ disappears at $(q,q^{-1})$.
The following table gives the ranges of $\zeta$ in the direct sum decompositions
of the four Harish--Chandra images.
\begin{center}
  \setlength{\tabcolsep}{1.4em}
  \begin{tabular}{lcc}
    \toprule
    & Generic $(r,s)$ & $(q,q^{-1})$\\
    \midrule
    Weight lattice type & $\Lambda\cap\ker(R+S)$ & $\Lambda$\\
    Root lattice type   & $M\cap\ker(R+S)$ & $M$\\
    \bottomrule
  \end{tabular}
\end{center}
\end{remark}

\subsection[Proof of Theorem~\ref*{thm:noniso}]{Proof of Theorem~\ref{thm:noniso}}
By Theorems~\ref{thm:one}~\textup{(ii)}, \ref{thm:double}~\textup{(i)} and~\ref{thm:rootdouble}~\textup{(i)},
the isomorphisms in part~\textup{(i)} are given by
\begin{equation*}
  \begin{split}
    Z(\breve{U}_{q,q^{-1}})&\xrightarrow{\ \sim\ }
      Z(\breve{U}_q)\otimes_{\mathbb{C}}\mathbb{C}[c_{\varpi_1}^{\pm1},\ldots,c_{\varpi_n}^{\pm1}],\\
    \mathfrak{z}_{\varpi_i}^{(q)}&\longmapsto C_{L_q(\varpi_i)}\otimes 1,
      \qquad c_{\varpi_i}\longmapsto 1\otimes c_{\varpi_i},\\[5pt]
    Z(U_{q,q^{-1}})&\xrightarrow{\ \sim\ }
      Z(U_q)\otimes_{\mathbb{C}}\mathbb{C}[c_1^{\pm1},\ldots,c_n^{\pm1}],\\
    Y_\lambda^{(q)}&\longmapsto C_{T(\lambda)}\otimes 1,
      \qquad c_i\longmapsto 1\otimes c_i,
  \end{split}
\end{equation*}
where $1\le i\le n$ and $\lambda\in M^+$.
Since the only invertible elements of $\mathbb{C}[\Psi]$ and $\mathbb{C}[M^+]$
are the nonzero scalars, part~\textup{(ii)} follows from Theorems~\ref{thm:one}
and~\ref{thm:center} together with part~\textup{(i)}.
Any $\mathbb{C}$-algebra isomorphism $A\to B$ restricts to an isomorphism
$Z_{\mathrm{u}}(A)\to Z_{\mathrm{u}}(B)$. Part~\textup{(iii)} follows since the
number of Laurent variables equals the transcendence degree over $\mathbb{C}$.\qed

\section*{Funding}
This work is supported in part by the Fundamental and Interdisciplinary
Disciplines Breakthrough Plan of the Ministry of Education of China
(JYB2025XDXM112), and the Science and Technology Commission of Shanghai
Municipality (Grant No.~22DZ2229014).

\section*{Declarations}
\noindent\textbf{Conflict of interest}\quad The authors declare that they have no conflict of interest.

\noindent\textbf{AI statement}\quad The authors used ChatGPT (OpenAI) for language polishing. The authors take full responsibility for the content of this work.

\end{document}